\pdfoutput=1
\documentclass[11pt,letterpaper]{article}
\usepackage[margin=1in]{geometry}
\usepackage[numbers,sort&compress]{natbib}
\usepackage[T1]{fontenc}
\usepackage{lmodern}
\usepackage{graphicx}
\usepackage{amsmath,amssymb,amsthm,mathtools,booktabs}
\usepackage{microtype,needspace}
\usepackage{xcolor,fancyhdr}
\usepackage[hidelinks,hypertexnames=false]{hyperref}
\hypersetup{pdftitle={Discontinuous least-squares finite elements for the stationary Fokker--Planck equation with absorbing boundaries},pdfauthor={Chunmei Wang}}
\numberwithin{equation}{section}
\newtheorem{theorem}{Theorem}[section]
\newtheorem{proposition}[theorem]{Proposition}
\newtheorem{lemma}[theorem]{Lemma}
\newtheorem{corollary}[theorem]{Corollary}
\theoremstyle{remark}
\newtheorem{example}[theorem]{Example}
\newcommand{\R}{\mathbb R}
\newcommand{\Th}{\mathcal T_h}
\newcommand{\Fi}{\mathcal F_h^{\rm i}}
\newcommand{\Fa}{\mathcal F_h}
\newcommand{\PP}{\mathbb P}
\newcommand{\LL}{\mathcal L}
\newcommand{\BB}{\mathcal B}
\newcommand{\Div}{\operatorname{div}}

\newcommand{\jump}[1]{[#1]}
\newcommand{\norm}[1]{\lVert #1\rVert}
\newcommand{\En}[1]{\lVert #1\rVert_{E,h}}
\newcommand{\dd}{\,\mathrm d}
\newcommand{\pubdoi}[1]{\url{https://doi.org/#1}}
\ifdefined\pdftrailerid\pdftrailerid{}\fi
\begin{document}
\title{Discontinuous least-squares finite elements for the stationary Fokker--Planck equation with absorbing boundaries}
\author{Chunmei Wang\\[3pt]
{\small Department of Mathematics, University of Florida}\\
{\small Gainesville, FL 32611, USA}\\
{\small \href{mailto:chunmei.wang@ufl.edu}{chunmei.wang@ufl.edu} }}
\date{}
\maketitle
\begin{abstract}
The occupation density of a diffusion killed at the boundary determines its mean exit time and the probabilities of exit through different boundary regions. We approximate the density by minimizing a residual of the stationary Fokker--Planck equation over one scalar polynomial per cell. For uniformly elliptic diffusion $D\in W^{2,\infty}$, drift $\mu\in W^{1,\infty}$ and backward Dirichlet $H^2$ regularity, the residual bounds the $L^2$ error of any piecewise $H^2$ field. On uniformly star-shaped polytopal meshes the stability factor is independent of relative subface size, and the discrete system is symmetric positive definite without a mesh-size restriction. At degree $k\ge2$, additional face and boundary approximation conditions give convergence for every $L^2$ source. For smooth solutions the density error and residual are $O(h^{k-1})$. A smooth example attains this order in the residual. On a Poisson benchmark, symmetric interior penalty gives smaller density errors at all four matched dimensions. Exact integration of its cell polynomials gives guaranteed, conservative error bounds. For an anisotropic diffusion, the coarsest forward mesh reverses the ordering of the left and right exit probabilities. Four finer meshes recover the ordering, and the finest mean exit time agrees with an independent backward calculation to within $0.16\%$.
\end{abstract}


\section{Introduction}

When a diffusing particle is absorbed at the boundary, two quantities of interest are the time it spends in the domain and the part of the boundary through which it leaves. The stationary forward equation encodes both in a single occupation density. Its integral gives the mean exit time, and its outward flux gives the exit distribution. These observables place different demands on a discretization. In the anisotropic example of Section~\ref{sec:ou}, the coarsest mesh predicts more exits through the left boundary despite a rightward drift. Independent backward solutions detect the reversal.

We seek a density approximation that remains solvable on locally refined and coarse meshes and that supplies an error check after the solve. The discontinuous least-squares formulation uses only cell polynomials. Its residual controls the density error under backward regularity, even if neighboring cells meet on a very short subface. The same residual can be evaluated on a field from another discretization. This allows an interior penalty solution to be checked on its own mesh.

Let $\Omega\subset\R^d$, $d=2$ or $3$, be a bounded, connected Lipschitz polygon or polyhedron. For a symmetric diffusion tensor $a$, a drift $\mu$, and a prescribed source $f\in L^2(\Omega)$, the stationary forward problem is
\begin{equation}
 \begin{aligned}
 \LL u&:=\sum_{i=1}^d\partial_i(\mu_i u)
       -\sum_{i,j=1}^d\partial_i\partial_j(D_{ij}u)=f
       &&\text{in }\Omega,\\
 u&=0 &&\text{on }\partial\Omega,\qquad D=\tfrac12 a .
 \end{aligned}
 \label{eq:pde}
\end{equation}
We assume uniformly elliptic $D\in W^{2,\infty}$ and $\mu\in W^{1,\infty}$. Our starting point is the scalar cell space and jump functional of Mu and Ye \cite[p.~307]{muye}. We use their admissible value and gradient exponents $(-3,-1)$, apply the strong forward operator to the coefficient products in \eqref{eq:pde}, and impose the absorbing trace exactly. Two related weak Galerkin methods of Wang and Zhang introduce face values and face gradients. The Fokker--Planck formulation uses weak derivatives of the coefficient products \cite[Theorem~4.2]{wzfp}. The nondivergence formulation uses a weak Hessian \cite[Theorem~4.4]{wznd}. Both analyze a discrete energy error. Here the strong forward operator acts on the cell polynomial, and backward duality estimates the density error of any piecewise $H^2$ field.

\noindent\textbf{Contributions.}
\begin{enumerate}
\setlength{\itemsep}{2pt}
\item \emph{Solvability at critical drift.} Lemma~\ref{lem:best} gives a positive definite least-squares matrix on every admissible mesh. For a linear inward drift, unstabilized conforming quadratics become singular on every level of a triangular mesh family. Proposition~\ref{prop:critical} shows that all real singular drift strengths on this family are positive and of order $h^{-2}$.
\item \emph{A residual bound for the density.} Backward duality converts the forward residual of any piecewise $H^2$ field into an $L^2$ error bound (Theorem~\ref{thm:stability}). Summing the adjoint traces over whole cell boundaries makes the stability factor independent of relative interior subface size. Turning the general estimate into a numerical upper bound requires control of the backward regularity constant. On the unit square Corollary~\ref{cor:square} gives explicit factors for identity diffusion with $\||\mu|\|_{L^\infty}<\sqrt{2}\pi$ on square cells and for constant scalar diffusion without drift on rectangular cells. Corollary~\ref{cor:flux} also bounds the negative part for nonnegative sources and the cellwise flux imbalance for general sources.
\item \emph{Endpoint convergence and residual lower bounds.} A trace-preserving polynomial approximation (Lemma~\ref{lem:cell}) gives convergence under the additional mesh conditions \eqref{eq:face-size} and \eqref{eq:bdy} for every $L^2$ source at degree $k\ge2$. Theorem~\ref{thm:rates} gives an $O(h^{k-1})$ upper bound for smooth solutions. A smooth example attains the residual exponent $k-1$, and a Hessian jump on the specified cut grids gives a matching $h^{1/2}$ residual law (Corollary~\ref{cor:smoothsharp} and Proposition~\ref{prop:cut}). On one hexagon--square family the finest measured density-error orders are $1.12$ and $2.01$ for degrees two and three.
\end{enumerate}

Differentiating $D_{ij}u$ in \eqref{eq:pde} produces lower-order terms even when $\mu=0$. With $b_i=\mu_i-\sum_j\partial_jD_{ij}$, the flux is $J(u)=bu-D\nabla u$, and the usual divergence-form Galerkin method uses
\[
 a_{\rm G}(w,v)=(D\nabla w,\nabla v)-(bw,\nabla v),\qquad w,v\in H^1_0(\Omega).
\]
A bounded drift and $D\in W^{1,\infty}$ suffice to define this form. For $u\in H^{k+1}(\Omega)$ and an $H^2$-regular adjoint, stable degree-$k$ conforming or adjoint-consistent interior penalty schemes can achieve $O(h^{k+1})$ accuracy in $L^2$ on standard regular mesh families \cite{abcm}. When $a_{\rm G}$ satisfies only a G{\aa}rding inequality, Galerkin solvability can require a sufficiently fine mesh \cite{schatz}. For $D=I$ and $\mu(x)=-\beta x$ on the unit square, both the conforming and the interior penalty systems on two triangles have no solution at $\beta=30$ for the source in Section~\ref{sec:drift}. The cell least-squares solution has a relative $L^2$ error of $0.282$. Its positive definiteness holds for each fixed drift. The stability factor may depend on drift strength.

An absorbing boundary arises for a diffusion killed at exit \cite[Section~6.2]{schuss}. Let $p$ solve $\partial_t p+\LL p=0$ with absorbing boundary data and initial density $p_0$. If $p(t)\to0$ in $L^2(\Omega)$ and $\int_0^\infty\norm{p(t)}_{H^2(\Omega)}\dd t<\infty$, integration in time gives \eqref{eq:pde} for the occupation density $u=\int_0^\infty p(t)\dd t$ with $f=p_0$. Equation \eqref{eq:pde} also allows signed sources, with total outward flux balancing the source. A reflecting boundary imposes $J(u)\cdot n=0$ and requires $\int_\Omega f=0$. Constants then belong to the kernel of the reflecting backward operator, so computing an invariant density requires a mass constraint and an inverse on a compatible subspace. Chang and Cooper \cite{chang} and Pareschi and Zanella \cite{pareschi} study schemes that preserve properties of time-dependent densities, including nonnegativity.

Masud and Bergman \cite{masud} developed a multiscale finite element method for the Fokker--Planck equation. The primal--dual weak Galerkin schemes of Wang and Wang \cite{pdwg} and Li and Wang \cite{liwang} move derivatives onto test functions and can accommodate nonsmooth coefficients. Our strong cell residual differentiates $D$ twice and $\mu$ once. Example~\ref{ex:rough} shows how a discontinuous diffusion tensor can produce a jump in the exact solution.

Mu and Ye \cite[p.~307 and Theorem~1]{muye} treat a strong nondivergence-form residual on meshes allowing hanging nodes. They allow integer jump exponents $s\ge-3$ and $t\ge-1$ and prove an order-$k-1$ discrete energy estimate for $s=t=-1$. In our dual estimate the weights $h_F^{-3}$ and $h_F^{-1}$ control the two backward traces on each face of diameter $h_F$. Ye and Zhang \cite{yez} approximate both the primal field and the flux and derive optimal-order estimates for those variables.

Related approaches include discontinuous Galerkin and interior penalty methods \cite{smears,fns}, continuous finite elements \cite{fhn}, finite element Hessians \cite{lakkispryer}, Cordès-based variational methods \cite{gallistl}, discrete Miranda--Talenti estimates \cite{neilanwu}, and primal--dual weak Galerkin methods \cite{wwnd}. Bensow and Larson \cite{bensow} combined discontinuous and continuous least-squares spaces for elliptic problems. For nondivergence-form equations, Qiu and Zhang \cite{qiuzhang} introduce the gradient as an independent variable in a first-order least-squares system and derive $L^2$-error estimates. Their adaptive algorithm uses the least-squares residual to mark elements. Li and Yang \cite{liyang} first approximate the gradient in a discontinuous space by least squares and then reconstruct the solution. For a consistent least-squares formulation the square root of the functional at an approximation is its error in the induced energy norm. First-order system theory relates this norm to solution norms through ellipticity estimates \cite{cai,bochev}. Here the unknown is the scalar density, and the norm to be bounded is its physical $L^2(\Omega)$ norm. Neilan, Salgado, and Zhang \cite{nsz} survey numerical methods for fully nonlinear equations and related elliptic problems.

On the smooth Poisson benchmark, symmetric interior penalty Galerkin (SIPG) gives smaller $L^2$ errors at all four matched dimensions. Applying the residual directly to those SIPG fields gives guaranteed bounds from their cell polynomials and the prescribed source (Table~\ref{tab:budget}(c)). A guarantee can substantially exceed the actual error. For the cubic cell least-squares solution on the $64\times64$ grid of the Hessian-jump test, the upper bound is $2.15\times10^4$ times the measured error. Unresolved source variation on cut cells accounts for over $99\%$ of the squared residual there (Section~\ref{sec:adaptive}). Section~\ref{sec:comparison} reports solver costs, and Section~\ref{sec:short} measures how shortening individual subfaces affects stability and conditioning.

Section~\ref{sec:continuous} gives coefficient and domain conditions for the continuous problem. Sections~\ref{sec:method}--\ref{sec:stability} develop the discretization and the residual bound. Section~\ref{sec:approx} proves convergence. Section~\ref{sec:numeric} includes equal-dimension comparisons, three-dimensional diffusion, residual-driven refinement, critical Galerkin drifts, a short-subface test and two absorbing diffusions. Section~\ref{sec:conclusion} summarizes the results. All functions are real-valued. The local $L^2$ norm and inner product carry the set as a subscript. An omitted subscript denotes $\Omega$. Vector and matrix norms inside integrals are Euclidean and Frobenius norms, respectively. A colon denotes the Frobenius product.

\section{The forward and backward Dirichlet problems}\label{sec:continuous}

The coefficient hypotheses for the analysis are $D=D^\top\in W^{2,\infty}(\Omega)^{d\times d}$, $\mu\in W^{1,\infty}(\Omega)^d$, and uniform ellipticity. Thus for some $0<\lambda\le\Lambda$,
\begin{equation}
 \lambda |\xi|^2\le \xi^\top D(x)\xi\le \Lambda |\xi|^2
 \quad(\xi\in\R^d,\ \text{a.e. }x\in\Omega).
 \label{eq:elliptic}
\end{equation}
Define the row divergence $\boldsymbol{\delta}_D$ by $(\boldsymbol{\delta}_D)_i=\sum_j\partial_jD_{ij}$, set $b=\mu-\boldsymbol{\delta}_D$, and the flux $J(w)=bw-D\nabla w$. Symmetry and the product rule give
\begin{align}
 \LL w &=\Div J(w)
       =-D:\nabla^2w+(\mu-2\boldsymbol{\delta}_D)\cdot\nabla w+(\Div b)w,\label{eq:expanded}\\
 \BB z &=-\Div(D\nabla z)-b\cdot\nabla z
       =-D:\nabla^2z-\mu\cdot\nabla z .\label{eq:backward}
\end{align}
Here $\nabla^2w$ denotes the Hessian. Let $X=H^2(\Omega)\cap H^1_0(\Omega)$ with its $H^2$ norm. Integration by parts gives $(\LL w,z)=(w,\BB z)$ for $w,z\in X$. The analysis uses the following regularity hypothesis.
\begin{equation}
 \begin{gathered}
 \text{For each }g\in L^2(\Omega)\text{ there is a unique }z\in X
 \text{ with }\BB z=g,\\[-2pt]
 \norm{z}_{H^2(\Omega)}\le C_B\norm{g}.
 \end{gathered}
 \tag{R}\label{eq:reg}
\end{equation}
The constant $C_B$ is independent of $g$. The following proposition verifies \eqref{eq:reg} under weaker coefficient assumptions than those needed to evaluate the forward strong residual.

\begin{proposition}[Backward regularity on convex domains]\label{prop:adj}
Let $\Omega$ be a bounded convex polygon or polyhedron in dimension $d=2$ or $3$. Suppose $D=D^\top\in W^{1,\infty}(\Omega)^{d\times d}$ satisfies \eqref{eq:elliptic} and $\mu\in L^\infty(\Omega)^d$. Then the backward Dirichlet problem satisfies \eqref{eq:reg}.
\end{proposition}
\begin{proof}
Set $A_0 z=-\Div(D\nabla z)$. Uniform ellipticity and Poincar\'e's inequality give a unique weak Dirichlet solution to $A_0z=g$ for every $g\in L^2(\Omega)$ by Lax--Milgram. On the convex domain, the entries of $D$ have Lipschitz representatives on $\overline\Omega$. Convex-domain Dirichlet regularity for symmetric Lipschitz diffusion coefficients \cite[Theorem~3.2.1.2]{grisvard} places the weak solution in $H^2(\Omega)$. Thus $A_0:X\to L^2(\Omega)$ is a bounded bijection. Since $b=\mu-\Div D$ is bounded (with $\Div D$ taken rowwise), $z\mapsto b\cdot\nabla z$ is compact from $X$ to $L^2(\Omega)$ by the compact embedding into $H^1(\Omega)$. It follows that $\BB=A_0-b\cdot\nabla$ is Fredholm of index zero.

To show injectivity, use the weak maximum principle argument of Gilbarg and Trudinger \cite[Theorem~8.1]{gt}. Let $\BB z=0$. Suppose $M=\operatorname*{ess\,sup} z>0$. This supremum is finite by Sobolev embedding in dimensions two and three. For $0<t<M$, test the divergence expression in \eqref{eq:backward} with $v=(z-t)^+\in H^1_0(\Omega)$. The weak gradient vanishes a.e. on a level set of a Sobolev function. Thus the drift integral can be restricted to $A_t=\{t<z<M\}$. Choose $q=4$ in dimension two or $q=6$ in dimension three, so $H^1_0(\Omega)\hookrightarrow L^q(\Omega)$. Ellipticity, H\"older's inequality, and the Sobolev inequality give
\[
 \lambda\norm{\nabla v}^2
 \le \norm{b}_{L^\infty}\norm{\nabla v}\norm{v}_{L^q}|A_t|^{1/2-1/q}
 \le C\norm{b}_{L^\infty}|A_t|^{1/2-1/q}\norm{\nabla v}^2.
\]
As $t\uparrow M$, $|A_t|\to0$. For $t$ sufficiently close to $M$ this forces $v=0$, contrary to $t<M$. Applying the same argument to $-z$ proves $z=0$. The Fredholm alternative and the bounded inverse theorem yield \eqref{eq:reg}.

\end{proof}

Condition \eqref{eq:reg} can fail on a nonconvex domain even for the Dirichlet Laplacian \cite{grisvard}. At the reentrant corner of an L-shaped domain, use polar coordinates with $0<\theta<3\pi/2$. Let $\chi(r)$ be smooth, equal to one near the vertex, and supported in the corner neighborhood. Then $z=\chi(r)r^{2/3}\sin(2\theta/3)$ belongs to $H^1_0(\Omega)\setminus H^2(\Omega)$, while $-\Delta z\in L^2(\Omega)$ since $z$ is harmonic near the vertex. Nonconvex \emph{cells} inside a convex domain, as in Section~\ref{sec:polygon}, leave the continuous Dirichlet problem unchanged. 

\begin{proposition}[Forward solvability]\label{prop:forward}
Under the standing coefficient hypotheses and \eqref{eq:reg}, for each $f\in L^2(\Omega)$ equation \eqref{eq:pde} has a unique strong solution $u\in X$, and $\norm{u}_{H^2(\Omega)}\le C\norm{f}$.
\end{proposition}
\begin{proof}
Equations \eqref{eq:expanded}--\eqref{eq:backward} imply
$\LL-\BB=2b\cdot\nabla+(\Div b)$. This difference is compact from $X$ to $L^2$ by the compact embedding into $H^1$. Hence $\LL$ is Fredholm of index zero. If $\LL w=0$, take $z=\BB^{-1}w\in X$. The zero traces of $w$ and $z$ give $\norm{w}^2=(w,\BB z)=(\LL w,z)=0$. The assertion follows by the Fredholm alternative and bounded inverse theorem.
\end{proof}

\begin{example}[A diffusion interface]\label{ex:rough}
Let $\Omega=(-1,1)^d$, $D=\kappa I$, $\mu=0$, with $\kappa=1$ for $x_1<0$ and $\kappa=2$ for $x_1>0$. Choose $\psi\in C_c^\infty(\Omega)$ nonzero on a portion of the interface. The function $u=\psi/\kappa$ satisfies $-\Delta(\kappa u)=-\Delta\psi$ in distributions and vanishes near the outer boundary. Its two traces at the interface differ. A penalty on the jump of $u$ itself would therefore penalize this exact solution even on a fitted mesh. If the interface cuts a cell, the strong residual of the constant cell polynomial $1$ contains a derivative of a surface measure. These two facts explain the role of coefficient regularity in the method below.
\end{example}

\section{Mesh and least-squares discretization}\label{sec:method}

Let $\Th$ be a finite partition of $\Omega$ into Lipschitz polytopes with disjoint interiors. Write $h_T=\operatorname{diam}T$, $h=\max_T h_T$. Each cell is star-shaped with respect to every point of a ball of radius $\rho h_T$, where $\rho>0$ is uniform. Write $\Fi$ for the interior planar faces and $\Fa$ for all faces. A coarse face meeting several neighbors is divided into their actual intersections with it. Every resulting interior face has exactly two owners, and the faces cover cell boundaries up to surface measure zero. Write $h_F=\operatorname{diam}F$, so $h_F\le h_T$ for every owner $T$. For the approximation results of Section~\ref{sec:approx}, we additionally assume
\begin{equation}
 \theta h_T\le h_F\le h_T\qquad(F\subset\partial T),\qquad \theta>0
 \quad\text{independent of the mesh}.\label{eq:face-size}
\end{equation}
This allows a fixed number of regular subdivisions such as a two-to-one interface. All mesh families have fixed shape parameters, fixed polynomial degree, and $h\le h_0$ for a fixed $h_0$. The positive lower bound in \eqref{eq:face-size} is needed when estimating negative powers of $h_F$ in the approximation proof.

For a cellwise function write $\jump{v}=v^+-v^-$ on an interior face, with normal $n$ pointing out of the plus cell. The boundary convention is $\jump{v}=v$. Gradients and Hessians of a broken function are taken on each cell. The broken space $H^2(\Th)$ consists of $L^2$ functions whose restrictions to the cells are in $H^2(T)$. Let $\Gamma_T$ be the union of boundary faces of $T$ lying on $\partial\Omega$ and set
\begin{equation}
 V_h^0=\{v\in L^2(\Omega):v|_T\in\PP_k(T),\ v|_{\Gamma_T}=0
                 \ \text{for every }T\}.
 \label{eq:space}
\end{equation}
Here $\PP_k(T)$ consists of polynomials of total degree at most $k$ and $k\ge2$ unless stated otherwise. Define, for $w,v\in H^2(\Th)$,
\begin{align}
 s_h(w,v)&=\sum_{F\in\Fa}h_F^{-3}(\jump{w},\jump{v})_F
       +\sum_{F\in\Fi}h_F^{-1}(\jump{\nabla w},\jump{\nabla v})_F,\label{eq:jump}\\
 A_h(w,v)&=\sum_{T\in\Th}(\LL_Tw,\LL_Tv)_T+s_h(w,v),
 \qquad \En{v}^2=A_h(v,v).\label{eq:form}
\end{align}
The cell operator $\LL_T$ is \eqref{eq:expanded} on $T$. Boundary value terms in \eqref{eq:jump} vanish for functions in $V_h^0$. Keeping them in the definition also allows the residual to measure nonzero boundary traces of general approximations.

For $v\in H^2(\Th)$ denote the data residual by
\begin{equation}
 R_h(v;f)^2=\sum_{T\in\Th}\norm{f-\LL_Tv}_T^2+s_h(v,v).\label{eq:residual}
\end{equation}
The discrete solution $u_h$ minimizes $R_h(v_h;f)^2$ over $V_h^0$. The analysis uses exact cell and face integrals. The normal equations are
\begin{equation}
 A_h(u_h,v_h)=\sum_{T\in\Th}(f,\LL_Tv_h)_T
 \qquad(v_h\in V_h^0).\label{eq:normal}
\end{equation}
No interface unknowns enter the trial space.

\begin{lemma}[Kernel and best approximation]\label{lem:best}
Under the standing coefficient hypotheses and \eqref{eq:reg}, the matrix of \eqref{eq:normal} is symmetric positive definite in any basis of $V_h^0$. Positive definiteness extends to $k=1$ (see Example~\ref{ex:p1} for the approximation at that degree). If $u$ is the solution of \eqref{eq:pde}, then
\begin{equation}
 \En{u-u_h}=R_h(u_h;f)=\min_{v_h\in V_h^0}\En{u-v_h}.
 \label{eq:best}
\end{equation}
\end{lemma}
\begin{proof}
If $A_h(v_h,v_h)=0$, the jumps of the function and of all first derivatives vanish. Summing the cellwise integration-by-parts formulas against smooth compactly supported tests first gives $v_h\in H^1(\Omega)$ and then $\partial_i v_h\in H^1(\Omega)$ for each $i$. The boundary trace is zero, so $v_h\in X$. Its elementwise equation coincides a.e. with $\LL v_h=0$. Proposition~\ref{prop:forward} gives $v_h=0$, proving definiteness and discrete well-posedness.

The traces of $u\in X$ and of $\nabla u$ match across interior faces. Hence $R_h(v;f)=\En{u-v}$ for all $v\in H^2(\Th)$. Consistency in \eqref{eq:normal} gives $A_h(u-u_h,v_h)=0$. For any trial function $v_h$, expansion of the square yields
\[
 \En{u-v_h}^2=\En{u-u_h}^2+\En{u_h-v_h}^2 .
\]
Taking $v_h=u_h$ in the residual identity and minimizing gives \eqref{eq:best}.
\end{proof}

\begin{example}[Failure at degree one]\label{ex:p1}
Take $D=I$ and $\mu=0$ on a convex polygon. Every cellwise affine test function satisfies $\LL_Tv_h=-\Delta v_h=0$. The discrete load in \eqref{eq:normal} is therefore zero for every source $f$. The positive definite matrix selects the unique solution $u_h=0$ on every mesh. For any nonzero $f$, $R_h(u_h;f)=\norm{f}$ and the $L^2$ error is $\norm{u}>0$. Smears and S\"uli also observed the zero response for degree one in their discontinuous Galerkin scheme \cite[after (3.4)]{smears}.
\end{example}

\begin{example}[Loss of solvability on two triangles]\label{ex:coarsedrift}
Split the unit square along $y=x$, take $D=I$ and $\mu=-\beta(x,y)^\top$, and impose zero exterior values. The conforming quadratic space has one basis function $\phi$, equal to $4(1-x)y$ below the diagonal and $4x(1-y)$ above it. Direct integration gives $\norm{\nabla\phi}^2=16/3$ and $\norm{\phi}^2=8/45$. Since $\Div b=-2\beta$,
\[
 a_{\rm G}(\phi,\phi)=\norm{\nabla\phi}^2-\beta\norm{\phi}^2
                       =\tfrac{8}{45}(30-\beta).
\]
For the trial function $c\phi$ with $\beta=30$ and $f=1$, the scalar Galerkin equation reads $0\cdot c=(1,\phi)=1/3$. Thus the system has no solution. The continuous problem has a unique solution by Propositions~\ref{prop:adj}--\ref{prop:forward}, and the broken quadratic normal matrix is positive definite by Lemma~\ref{lem:best}. Section~\ref{sec:drift} gives the corresponding interior penalty matrix and compares all three methods for a known exact solution.
\end{example}

\begin{proposition}[Critical drift on a refining triangular mesh]\label{prop:critical}
Let $\Omega=(0,1)^2$, $D=I$ and $\mu(x)=-\beta x$. Divide the square into $N^2$ squares of side $H=1/N$, split each along its southwest-to-northeast diagonal, and impose homogeneous Dirichlet data. For each $N\ge1$ the conforming quadratic Galerkin matrix is singular for at least one real $\beta$. Every real singular parameter is positive and satisfies
\[
                       cH^{-2}\le \beta\le CH^{-2},
\]
with positive constants independent of $N$. On these same meshes the broken quadratic least-squares matrix is positive definite for every real $\beta$.
\end{proposition}
\begin{proof}
Write $X_H$ for the conforming space and $K+\beta G$ for its matrix. For test function $w$ and trial function $v$ the two forms are $(\nabla v,\nabla w)$ and $(xv,\nabla w)$. The free quadratic nodes form the interior half-step lattice, of odd cardinality $(2N-1)^2$. Integration by parts gives $G+G^\top=-2M$, where $M$ is the positive definite mass matrix. Write $-G=M+S$ with $S$ skew-symmetric. The matrices $M+tS$ are invertible for $0\le t\le1$ since their symmetric part is positive definite. Consequently $\det(-G)>0$ and $\det G<0$. The polynomial $\det(K+\beta G)$ starts positive at $\beta=0$ and is negative for sufficiently large positive $\beta$. It has a positive real zero.

At any real zero, take a nonzero real null function $v\in X_H$. Testing with $v$ gives $\norm{\nabla v}^2=\beta\norm{v}^2$, so $\beta>0$ and the polynomial inverse estimate yields $\beta\le CH^{-2}$. For the reverse bound, set $r=|x|$, $m=r^2$ and $W=\norm{r\nabla v}$. Extend $v$ by zero to the positive quadrant. At each radius the angular Dirichlet Poincar\'e inequality on $(0,\pi/2)$ has first eigenvalue $4$. Integration in the radius gives $W^2\ge4\norm{v}^2$ (first for smooth compactly supported functions, then by density). Since $\Delta m=4$ and $x\cdot\nabla m=2m$, integration by parts yields
\[
 a_{\rm G}(v,mv)=W^2-2\norm{v}^2\ge\tfrac12 W^2.
\]
In particular the drift contribution to this test is zero.

Let $I_H$ be the quadratic nodal interpolant and $\delta=mv-I_H(mv)$. Both terms have zero boundary trace. We claim
\[
               \norm{\delta}+H\norm{\nabla\delta}\le C H^2 W .
\]
On a triangle $T$, take a constant $m_T=m(x_T)$ at any point $x_T\in T$ and put $r_T=\max_T r$. The interpolant reproduces $m_Tv$. The scaled $H^2$ interpolation estimate applied to $(m-m_T)v$, the bound $\|m-m_T\|_{L^\infty(T)}\le CH r_T$, and $H\norm{\nabla^2v}_T\le C\norm{\nabla v}_T$ bound the local left side by $CH^2(r_T\norm{\nabla v}_T+\norm{v}_T)$. On $T$, $r_T\le r+\sqrt{2}H$. Square summation, $H\norm{\nabla v}\le C\norm{v}$, and $\norm{v}\le W/2$ prove the claim.

Now $a_{\rm G}(v,I_H(mv))=0$. Integrating the transport term in $a_{\rm G}(v,\delta)$ by parts on $\Omega$, and using $\|\Div(xv)\|\le 2\norm{v}+W$, gives
\[
 \tfrac12 W^2\le a_{\rm G}(v,\delta)
 \le \norm{\nabla v}\norm{\nabla\delta}
       +\beta(2\norm{v}+W)\norm{\delta}
 \le C(H\sqrt{\beta}+\beta H^2)W^2 .
\]
Thus $H\sqrt{\beta}$ is bounded below by a positive constant, proving the lower estimate. Positive definiteness of the least-squares matrix follows from Lemma~\ref{lem:best} for each fixed $\beta$.
\end{proof}

For a fixed drift, the lower bound excludes Galerkin singularity on all sufficiently fine meshes, consistently with the fine-mesh solvability result of Schatz \cite{schatz}. At a singular parameter, solvability depends on the load. For instance, if a nonzero $\psi_H\in X_H$ represents a left null vector, $f=\psi_H$ has a nonzero pairing with that vector. The threshold concerns the unstabilized conforming quadratic form $a_{\rm G}$ in the original variable. For this gradient drift, set $V=\beta|x|^2/2$ and $w=e^V u$. Then $J(u)=-e^{-V}\nabla w$, so $-\Div(e^{-V}\nabla w)=f$ with $w=0$ on the boundary. For each fixed real $\beta$ the weight has a positive minimum, and conforming Galerkin in $w$ gives a symmetric positive definite matrix on every mesh. Exponential fitting and edge-averaged elements exploit related drift--diffusion structure \cite{bmp,xz}. Proposition~\ref{prop:critical} quantifies the mesh threshold for the stated formulation. Positive definiteness of cell least squares in the original variable gives algebraic solvability. Its backward regularity constant in \eqref{eq:reg} can depend on $\beta$.

\section{Uniform control of the \texorpdfstring{$L^2$}{L2} error}\label{sec:stability}

For $v\in H^1(T)$ the full-boundary trace estimate reads
\begin{equation}
 \norm{v}_{\partial T}^2\le C\big(h_T^{-1}\norm{v}_T^2+
                   h_T\norm{\nabla v}_T^2\big).\label{eq:trace}
\end{equation}
Indeed, if $x_T$ is the center of the interior ball, then $(x-x_T)\cdot n_T\ge\rho h_T$ on each planar face with outward normal $n_T$. Applying the divergence theorem to $(x-x_T)v^2$ and using Cauchy--Schwarz proves \eqref{eq:trace}, first for smooth functions and then by density. This version sums the traces on all subfaces of a cell at once.

\begin{theorem}[Residual control in $L^2$]\label{thm:stability}
Under the standing coefficient hypotheses and \eqref{eq:reg}, let $u$ solve \eqref{eq:pde}. Let the cells satisfy the star-shapedness condition of Section~\ref{sec:method} and let the faces partition their boundaries. There is a constant $C_S$ independent of the mesh such that
\begin{equation}
  \norm{w}\le C_S\En{w}\quad (w\in H^2(\Th)),\qquad
  \norm{u-v}\le C_S R_h(v;f)\quad (v\in H^2(\Th)).\label{eq:stability}
\end{equation}
\end{theorem}
\begin{proof}
For $g\in L^2(\Omega)$ take $z\in X$ with $\BB z=g$ from \eqref{eq:reg}. Two integrations by parts on each cell give
\[
 (\LL_T w,z)_T=(w,\BB z)_T+
 \int_{\partial T}\big(z J(w)\cdot n_T+wD\nabla z\cdot n_T\big)\dd s .
\]
The coefficient traces are single valued, as are those of $z$ and $\nabla z$. On the outer boundary $z=0$. Summing the preceding identity gives, with $n$ outward on the outer boundary,
\begin{align}
 (w,g)={}&\sum_T(\LL_Tw,z)_T
  -\sum_{F\in\Fi}\int_F z\{b\jump{w}-D\jump{\nabla w}\}\cdot n\dd s\notag\\
 &-\sum_{F\in\Fa}\int_F\jump{w}\,D\nabla z\cdot n\dd s .\label{eq:green}
\end{align}
The zero trace of the adjoint solution removes the outer-boundary term containing $\nabla w$. The traces in this calculation exist in $L^2$ on each face because $w|_T,z|_T\in H^2(T)$ and $D,b\in W^{1,\infty}$.

Weighted Cauchy--Schwarz bounds the absolute value of the face terms by $C s_h(w,w)^{1/2} S_h(z)$, where
\[
 S_h(z)^2=\sum_{F\in\Fi}h_F\norm{z}_F^2
      +\sum_{F\in\Fa}h_F^3\big(\norm{z}_F^2+\norm{\nabla z}_F^2\big).
\]
Since $h_F\le h_T$ and subfaces partition each cell boundary, \eqref{eq:trace} applied to $z$ and its first derivatives gives
\[
 S_h(z)^2\le C\sum_T
 \big((1+h_T^2)\norm{z}_T^2
     +(h_T^2+h_T^4)\norm{\nabla z}_T^2+h_T^4\norm{\nabla^2z}_T^2\big)
 \le C\norm{z}_{H^2(\Omega)}^2 .
\]
The volume term in \eqref{eq:green} is bounded by
$(\sum_T\norm{\LL_T w}_T^2)^{1/2}\norm{z}$. Invoking \eqref{eq:reg} yields $|(w,g)|\le C_S\En{w}\norm{g}$. Taking the supremum over $\norm{g}=1$ proves the first bound. The proof uses the geometry only through the uniform trace estimate \eqref{eq:trace}, the face partition, and $h_F\le h_T$. In particular, it allows arbitrarily small subfaces and also applies to any other cell family with the same trace estimate. Apply it to $w=u-v$ and use $\En{u-v}=R_h(v;f)$ to obtain the second.
\end{proof}

Let $C_{\rm tr}$ denote the constant in \eqref{eq:trace}. The three coefficients in the bound for $S_h(z)^2$ are each at most $(1+h_0^2)\max\{1,h_0^2\}$. The volume term in \eqref{eq:green} contributes $C_B$. Combining the face terms with \eqref{eq:reg} gives the admissible constant
\[
 K_{\rm tr}=\sqrt{C_{\rm tr}}\,\sqrt{1+h_0^2}\,\max\{1,h_0\},
 \qquad C_S=C_B\Big[1+c_d K_{\rm tr}
       \big(\norm{D}_{L^\infty}+\norm{b}_{L^\infty}\big)\Big],
\]
where $c_d$ depends only on the dimension. The constant can grow as diffusion weakens. For $D=\varepsilon I$, $\mu=0$ on the unit square, $w=\sin(\pi x)\sin(\pi y)$ has zero jumps and zero boundary trace. Hence $\En{w}=2\pi^2\varepsilon\norm{w}$, so every admissible $C_S$ is at least $(2\pi^2\varepsilon)^{-1}$. Evaluating $R_h$ supplies the indicator. Converting it to a numerical upper bound for the $L^2$ error requires upper bounds for the backward regularity constant $C_B$ and the other factors in $C_S$.

\begin{corollary}[Explicit factors on square and rectangular meshes]\label{cor:square}
Let $\Omega=(0,1)^2$ with homogeneous Dirichlet data, and set $\lambda_1=2\pi^2$. First take $D=I$ on a partition into axis-aligned squares and let $H$ be the largest side. For $\mu=0$ and every $v\in H^2(\Th)$,
\begin{equation}
 \norm{u-v}\le \left(\frac{3}{\lambda_1}+2H^2\right) R_h(v;f)
 \qquad(D=I,\ \mu=0).
 \label{eq:squarebound}
\end{equation}
On the same square partition with $D=I$, let $\mu$ satisfy the standing coefficient hypotheses and put $U=\||\mu|\|_{L^\infty(\Omega)}$, using the Euclidean length of the drift vector. If $U<\sqrt{\lambda_1}$, an admissible factor in $\norm{u-v}\le C_\mu(H) R_h(v;f)$ is
\begin{equation}
 C_\mu(H)=K_0(H)\frac{1+UH}{1-U/\sqrt{\lambda_1}},
 \qquad K_0(H)=3/\lambda_1+2H^2 .
 \label{eq:driftsquare}
\end{equation}
For $D=\nu I$ with constant $\nu>0$ and $\mu=0$, consider a partition into axis-aligned rectangles. Let $s_T,t_T$ be the longer and shorter sides, $H=\max_T s_T$, $\chi=\max_T s_T/t_T$, and $A_\chi=4(1+\chi)$. For the residual formed with the original diffusion $\nu I$ and every $v\in H^2(\Th)$,
\begin{equation}
 \norm{u-v}\le K_{\nu,\chi}(H)R_h(v;f),\qquad
 K_{\nu,\chi}(H)^2=\frac{\nu^{-2}+A_\chi}{\lambda_1^2}
             +\frac{(4+A_\chi)H^2}{\lambda_1}+4H^4 .
 \label{eq:rectbound}
\end{equation}
All three estimates allow hanging nodes.
\end{corollary}
\begin{proof}
For $-\Delta z=g$ with zero trace, the sine expansion gives $\norm{z}\le\lambda_1^{-1}\norm{g}$, $\norm{\nabla z}\le\lambda_1^{-1/2}\norm{g}$ and $\norm{\nabla^2z}=\norm{g}$. On a square $T$ of side $s$, the one-dimensional endpoint estimate in each coordinate gives $\|p\|_{\partial T}^2\le 8s^{-1}\|p\|_T^2+4s\|\nabla p\|_T^2$ for $p\in H^1(T)$. To see the constants, on the interval $(0,s)$ use $\max_{\xi\in\{0,s\}}|p(\xi)|^2\le 2s^{-1}\int_0^s |p|^2+2s\int_0^s|p'|^2$. In \eqref{eq:green}, weighted Cauchy--Schwarz on the volume, gradient-jump and value-jump terms gives the squared adjoint factor
\[
 \norm{z}^2+\sum_{F\in\Fi}h_F\norm{z}_F^2
             +\sum_{F\in\Fa}h_F^3\norm{\partial_n z}_F^2
 \le 9\norm{z}^2+12H^2\norm{\nabla z}^2+4H^4\norm{\nabla^2z}^2 .
\]
Here each subface has length at most its owner's side. Applying the square trace bound to $z$ and its derivatives and summing over whole cell boundaries gives the inequality. The right side is at most $(3/\lambda_1+2H^2)^2\norm{g}^2$, which proves \eqref{eq:squarebound} by duality.

For the drifted problem take $\BB z=-\Delta z-\mu\cdot\nabla z=g$. The same sine-series estimates with $-\Delta z$ as load give $\|\nabla z\|\le\lambda_1^{-1/2}\|\Delta z\|$ and hence $(1-U/\sqrt{\lambda_1})\|\Delta z\|\le\|g\|$. In \eqref{eq:green} keep the full forward operator in the volume residual. The preceding bound for the three adjoint factors is now $K_0(H)\|\Delta z\|$. The additional term pairs the value jump with $(\mu\cdot n)z$ on interior subfaces. Its adjoint factor is at most
\[
 U\Big(\sum_{F\in\Fi} h_F^3\|z\|_F^2\Big)^{1/2}
 \le UH\Big(\sum_{F\in\Fi}h_F\|z\|_F^2\Big)^{1/2}
 \le UH K_0(H)\|\Delta z\| .
\]
Combining the two bounds in the Green identity gives \eqref{eq:driftsquare}.

For \eqref{eq:rectbound} take $-\Delta z=g$ with zero boundary trace and use $z/\nu$ in \eqref{eq:green}. The volume pairs with $z/\nu$. The diffusion cancels from the two face factors, which are $z$ and $\partial_n z$. On a rectangle the endpoint estimate on each pair of opposite sides gives
\[
 \|p\|_{\partial T}^2\le 4(s_T^{-1}+t_T^{-1})\|p\|_T^2
                 +4s_T\|\nabla p\|_T^2
 \le A_\chi s_T^{-1}\|p\|_T^2+4s_T\|\nabla p\|_T^2 .
\]
Each subface has $h_F\le s_T$ for either owner. Applying this trace estimate to $z$ and its first derivatives bounds the squared adjoint factor by
$(\nu^{-2}+A_\chi)\|z\|^2+(4+A_\chi)H^2\|\nabla z\|^2+4H^4\|\nabla^2 z\|^2$.
The sine-series estimates give \eqref{eq:rectbound}, which reduces to \eqref{eq:squarebound} when $\nu=\chi=1$.
\end{proof}

In particular $\En{\cdot}$ is a norm on the broken space. The same estimates give data stability for the computed solution. If $u_h^1,u_h^2$ are computed on the same mesh with loads $f_1,f_2$, testing the difference of their normal equations with $u_h^1-u_h^2$ gives $\En{u_h^1-u_h^2}\le\norm{f_1-f_2}$. Theorem~\ref{thm:stability} transfers this estimate to $L^2(\Omega)$.

The residual also gives an a posteriori bound for the computed solution. For each cell define
\[
 \eta_T^2=\norm{f-\LL_Tu_h}_T^2+
  \frac12\sum_{\substack{F\in\Fi\\F\subset\partial T}}
  \left(h_F^{-3}\norm{\jump{u_h}}_F^2+
        h_F^{-1}\norm{\jump{\nabla u_h}}_F^2\right).
\]
The exterior trace is zero and each interior face has two owners. Thus
$\sum_T\eta_T^2=R_h(u_h;f)^2=\En{u-u_h}^2$ under exact integration, and
$\norm{u-u_h}\le C_S(\sum_T\eta_T^2)^{1/2}$.

\begin{corollary}[Negative part and cell flux balance]\label{cor:flux}
Under the hypotheses of Theorem~\ref{thm:stability}, if $f\ge0$ a.e., then $u\ge0$ a.e. and $u_h^-=\max\{-u_h,0\}$ satisfies
\[
 \norm{u_h^-}\le\norm{u-u_h}\le C_S R_h(u_h;f).
\]
For any source $f\in L^2(\Omega)$, write $J_T=J(u_h|_T)$ and let
$d_T=\int_{\partial T}J_T\cdot n_T\dd s-\int_T f\dd x$ be the cell's outward flux defect. Then
\[
 |d_T|\le |T|^{1/2}\norm{f-\LL_Tu_h}_T,\qquad
 \left(\sum_T |T|^{-1} d_T^2\right)^{1/2}\le R_h(u_h;f).
\]
Each cell uses its own flux trace on an interior face.
\end{corollary}
\begin{proof}
For $g\ge0$ in $L^2(\Omega)$ let $z=\BB^{-1}g$. The maximum principle argument in Proposition~\ref{prop:adj} applied to $-z$ gives $z\ge0$. Then $(u,g)=(f,z)\ge0$ for $f\ge0$, proving the sign of $u$. The pointwise inequality $u_h^-\le |u-u_h|$ and Theorem~\ref{thm:stability} imply the first assertion. For the second, $\Div J_T=\LL_Tu_h$ gives $d_T=\int_T(\LL_Tu_h-f)\dd x$. Cauchy--Schwarz and a sum over cells yield the bounds.
\end{proof}

A converse bound in the $L^2$ norm fails for general $L^2$ data. For the Poisson operator on a fixed uniform $N$-by-$N$ square mesh of $(0,1)^2$, take $k=2$ and
$f_m=2\sin(2\pi mNx)\sin(2\pi mNy)$, $m=1,2,\ldots$.
This source has unit norm and zero mean on each cell. Since $-\Delta v_h$ is constant on each cell, the discrete load vanishes and $u_h=0$. The exact solution is $u=f_m/(8\pi^2m^2N^2)$, so $R_h(u_h;f_m)=1$ while $\norm{u-u_h}\to0$ as $m\to\infty$.

This fixed-mesh family has unbounded ratios of the guaranteed upper bound to the density error. Along a refinement sequence with $E_0=\norm{u-v_h}>0$, let $K_h$ be the factor used in the upper bound and write the effectivity as $\mathcal I_h=K_hR_h(v_h;f)/E_0$. If $K_h$ stays bounded above and away from zero, and the actual rates satisfy $R_h(v_h;f)\asymp h^p$ and $E_0\asymp h^q$, then $\mathcal I_h\asymp h^{p-q}$. In particular $p=k-1$ and $q=k+1$ would give $h^{-2}$ growth. The stability bound alone gives neither of these two-sided rates.

\section{Boundary-preserving approximation and convergence}\label{sec:approx}

For a boundary cell let $K_T=\{p\in\PP_k(T):p|_{\Gamma_T}=0\}$. The boundary approximation uses the uniform polynomial trace bound
\begin{equation}
 \inf_{q\in K_T}\norm{p-q}_T
 \le C_\Gamma h_T^{1/2}\norm{p}_{\Gamma_T}
 \qquad(p\in\PP_k(T),\ |\Gamma_T|>0).\tag{B}\label{eq:bdy}
\end{equation}
Here $|\Gamma_T|$ denotes surface measure. At fixed $k$ a single $C_\Gamma$ must work on every boundary cell in the family. For interior cells put $K_T=\PP_k(T)$. Condition \eqref{eq:bdy} concerns only cells with exterior boundary faces.

A concrete mesh class satisfying \eqref{eq:bdy} consists of boundary cells that are shape-regular affine images of a fixed finite list of polytopes with marked unions of boundary faces. In particular it covers shape-regular simplices and rectangular boxes of bounded aspect ratio when their exterior sides are complete faces. To see this, on a reference cell the trace seminorm has kernel $\widehat K=\{\widehat p\in\PP_k(\widehat T):\widehat p|_{\widehat\Gamma}=0\}$. It thus induces a norm on the reference quotient $\PP_k(\widehat T)/\widehat K$. Equivalence with the quotient volume norm follows by finite dimensionality. Under each affine map the volume and surface measures scale within fixed factors of $h_T^d$ and $h_T^{d-1}$, respectively. Taking the maximum over the finitely many markings proves \eqref{eq:bdy}. Interior cells may still vary within the shape and face conditions of Section~\ref{sec:method}.

Even at degree two, the ordinary cell projection can violate the boundary data. On the unit square put $g(t)=t(1-t)$ and $m=\int_0^1g(t)\dd t=1/6$. The $L^2$ projection of $u=g(x)g(y)$ onto $\PP_2$ is $m(g(x)+g(y))-m^2$. Indeed, the remainder $(g(x)-m)(g(y)-m)$ is orthogonal to every monomial of total degree at most two because $g-m$ is orthogonal to $1$ and $t$ on $(0,1)$. At $(0,1/2)$ the projection equals $1/72$, although $u$ vanishes along the entire edge.

For $u\in H^2(T)$ introduce the local Hessian approximation error
\begin{equation}
 e_T(u)=\inf_{p\in\PP_k(T)}\norm{\nabla^2(u-p)}_T .
 \label{eq:osc}
\end{equation}
Only this quantity will need to decay under refinement. The next lemma constructs admissible approximations that have the same accuracy after boundary conditions have been imposed.

\begin{lemma}[Cell approximation]\label{lem:cell}
Let $T$ satisfy the cell shape condition, and let $u\in H^2(T)$. If $|\Gamma_T|>0$, assume $u|_{\Gamma_T}=0$ and \eqref{eq:bdy} on $T$. Then there is $q_T\in K_T$ such that, for $j=0,1,2$,
\begin{equation}
 \norm{\nabla^j(u-q_T)}_T\le C h_T^{2-j}e_T(u),
 \qquad \nabla^0v=v,\quad \nabla^1v=\nabla v .
 \label{eq:local}
\end{equation}
\end{lemma}
\begin{proof}
The finite-dimensional Hessian image of $\PP_k(T)$ is closed, so some $p_0$ attains \eqref{eq:osc}. Write $e=u-p_0$ and let a bar denote a cell mean. Take $p=p_0+\bar e+\overline{\nabla e}\cdot(x-\bar x)$. Then $u-p$ and each component of its gradient have zero mean, and the Hessian error is still $e_T(u)$. The scaled mean-zero Poincar\'e inequality on these uniformly star-shaped cells, applied first to the gradient and then to the function, gives
\begin{equation}
 \norm{\nabla(u-p)}_T\le Ch_T e_T(u),\qquad
 \norm{u-p}_T\le Ch_T^2 e_T(u).
 \label{eq:affine}
\end{equation}
The uniformity of this Poincar\'e inequality also follows from the degree-zero polynomial approximation estimate on domains star-shaped with respect to a ball \cite{dupont}. Set $q_T=p$ on an interior cell.

If $|\Gamma_T|>0$, use $u=0$ on $\Gamma_T$, \eqref{eq:trace} and \eqref{eq:affine} to obtain
$\norm{p}_{\Gamma_T}\le\norm{u-p}_{\partial T}\le C h_T^{3/2}e_T(u)$. Take $q_T$ to be the $L^2(T)$ projection of $p$ onto $K_T$. Then \eqref{eq:bdy} gives $\norm{p-q_T}_T\le C h_T^2 e_T(u)$. To see the inverse bound $\norm{\nabla^jr}_T\le C h_T^{-j}\norm{r}_T$ for $r\in\PP_k(T)$, scale lengths by $h_T$. The scaled cell contains a ball of radius $\rho$ and lies in the concentric unit ball. Polynomial norms on these fixed balls are equivalent for fixed $k$. Apply this inequality to $p-q_T$ and combine with \eqref{eq:osc} and \eqref{eq:affine}.
\end{proof}

\begin{theorem}[Convergence for $L^2$ data and smooth-solution rates]\label{thm:rates}
Under the standing coefficient hypotheses and \eqref{eq:reg}, consider a family of meshes satisfying the cell shape condition, \eqref{eq:face-size}, and \eqref{eq:bdy} uniformly. For fixed $k\ge2$ and $f\in L^2(\Omega)$, the solutions of \eqref{eq:pde} and \eqref{eq:normal} satisfy
\begin{equation}
 \En{u-u_h}+\norm{u-u_h}\le C\Big(\sum_T e_T(u)^2\Big)^{1/2}
      \longrightarrow 0\qquad(h\to0).\label{eq:endpoint}
\end{equation}
If $u|_T\in H^m(T)$ on every cell for a fixed integer $2\le m\le k+1$, then
\begin{equation}
 \En{u-u_h}+\norm{u-u_h}\le C
  \Big(\sum_T h_T^{2(m-2)}|u|_{H^m(T)}^2\Big)^{1/2}.
 \label{eq:smooth}
\end{equation}
In particular $u\in H^{k+1}(\Omega)\cap H^1_0(\Omega)$ gives the upper bound $Ch^{k-1}|u|_{H^{k+1}(\Omega)}$.
\end{theorem}
\begin{proof}
Let $q_h|_T=q_T$ from Lemma~\ref{lem:cell}, so $q_h\in V_h^0$. Write $v=u-q_h$. Boundedness of the expanded coefficients in \eqref{eq:expanded} gives
\[
 \norm{\LL_Tv}_T\le C\big(\norm{\nabla^2v}_T+\norm{\nabla v}_T+\norm{v}_T\big)
 \le C e_T(u).
\]
For each jump use the sum of its two trace contributions, with the usual factor of two after squaring. By \eqref{eq:face-size} and \eqref{eq:trace},
\begin{align*}
 s_h(v,v)&\le C\sum_T
  \big(h_T^{-3}\norm{v}_{\partial T}^2+h_T^{-1}\norm{\nabla v}_{\partial T}^2\big)\\
 &\le C\sum_T
  \big(h_T^{-4}\norm{v}_T^2+h_T^{-2}\norm{\nabla v}_T^2+\norm{\nabla^2v}_T^2\big)
 \le C\sum_T e_T(u)^2 .
\end{align*}
Apply \eqref{eq:best} and \eqref{eq:stability} to get the inequality in \eqref{eq:endpoint}.

For its limiting assertion, let $M_T$ be the cell average of the symmetric matrix $\nabla^2u$ and $M_h$ the resulting piecewise constant matrix field. Because $k\ge2$, the polynomial $x^\top M_T x/2$ is admissible in \eqref{eq:osc}, so $\sum_T e_T(u)^2\le\norm{\nabla^2u-M_h}^2$. Cell averaging is an $L^2$ contraction. For a continuous matrix field on $\overline\Omega$, the error of cell averaging tends uniformly to zero by uniform continuity. Density of such fields in $L^2(\Omega)^{d\times d}$ proves $M_h\to \nabla^2u$ in $L^2$ for any family with $h\to0$. Proposition~\ref{prop:forward} ensures $u\in X$ for every source considered here.

Finally, averaged Taylor approximation on domains uniformly star-shaped with respect to a ball \cite{dupont} gives $e_T(u)\le C h_T^{m-2}|u|_{H^m(T)}$ for $2\le m\le k+1$ (for $m=2$, take the zero polynomial). Substitution proves \eqref{eq:smooth}.
\end{proof}

At $H^2$ regularity, \eqref{eq:endpoint} gives convergence even though \eqref{eq:smooth} has no positive power of $h$ at $m=2$. For smoother solutions the $L^2$ rate in \eqref{eq:smooth} comes from stability. To see the obstacle to an Aubin--Nitsche improvement, put $e=u-u_h$ and solve $\BB z=e$ using \eqref{eq:reg}. In \eqref{eq:green} the volume residual $\LL_Te$ is paired with $z$. Galerkin orthogonality instead pairs it with $\LL_T v_h$ and pairs the jumps of $e$ with jumps of $v_h$. Thus one cannot simply subtract an interpolant of $z$ from the Green identity using $A_h(e,v_h)=0$. At $H^2$ regularity, combining the local approximation estimate \eqref{eq:local} with the trace inequality \eqref{eq:trace} controls the terms weighted by $h_F^{-3}$ and $h_F^{-1}$, but supplies no extra power of $h$. A higher rate would require a further dual approximation estimate or additional cancellation.

\begin{corollary}[Sharpness of the smooth-data residual rate]\label{cor:smoothsharp}
For every fixed $k\ge2$ there is a solution $u\in C_c^\infty((0,1)^2)$ of the Poisson problem with $f=-\Delta u$ for which the degree-$k$ method on all sufficiently fine uniform dyadic square meshes satisfies
\[
 c_k h^{k-1}\le R_h(u_h;f)\le C_k h^{k-1},
\]
where $0<c_k\le C_k$ are independent of $h$.
\end{corollary}
\begin{proof}
Put $Q=[1/4,3/4]^2$, choose $\chi\in C_c^\infty((0,1)^2)$ equal to one on a neighborhood of $Q$, and set $u(x)=\chi(x)x_1^{k+1}$. For $N=2^j$, $j\ge2$, the square $Q$ contains $N^2/4$ complete cells of side $H=1/N$. On each such cell $T$, $f=-k(k+1)x_1^{k-1}$, whereas $-\Delta v_h|_T\in\PP_{k-2}(T)$. Under translation and scaling to $\widehat T=(0,1)^2$, all terms of $(a_{T,1}+H\xi_1)^{k-1}$ except $H^{k-1}\xi_1^{k-1}$ belong to $\PP_{k-2}(\widehat T)$, where $a_T$ is the lower-left vertex. It follows that
\[
 \inf_{p\in\PP_{k-2}(T)}\norm{f-p}_T
 =k(k+1)H^k\inf_{\widehat p\in\PP_{k-2}(\widehat T)}
                 \norm{\xi_1^{k-1}-\widehat p}_{\widehat T}.
\]
The reference distance is positive because the polynomial space is closed and omits $\xi_1^{k-1}$. Squaring and summing over these cells bounds every squared residual from below by $c H^{2k-2}$. The upper bound follows from \eqref{eq:best} and Theorem~\ref{thm:rates}, with $h=\sqrt{2}H$.
\end{proof}

\section{Numerical experiments}\label{sec:numeric}

\subsection{A smooth solution with variable coefficients}

On $\Omega=(0,1)^2$ take
\begin{equation}
 \begin{gathered}
 D=\begin{pmatrix}1+x^2/8&xy/16\\ xy/16&1+y^2/8\end{pmatrix},
 \qquad \mu=\tfrac14(x,-y)^\top,\\
 u=x(1-x)y(1-y)(1+x+2y).
 \end{gathered}
 \label{eq:data}
\end{equation}
The drift, off-diagonal diffusion, and derivatives of the diffusion all enter this example. The tensor is smooth and satisfies $D\succeq I$, so Proposition~\ref{prop:adj} applies on the unit square. We differentiate the products in \eqref{eq:pde} for $f$ (supplementary material, Section~S1). For assembly, \eqref{eq:expanded} gives the independent expression
\[
 \LL v=-(1+x^2/8)v_{xx}-(xy/8)v_{xy}-(1+y^2/8)v_{yy}
        -(3x/8)v_x-(7y/8)v_y-5v/8 .
\]

\begin{figure}[tbp]
\centering
\includegraphics[width=0.76\linewidth]{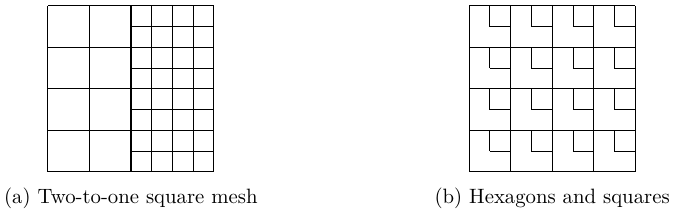}
\caption{Meshes of the unit square at $N=4$. Each L-shaped hexagon in (b) carries one total-degree polynomial}
 \label{fig:meshes}
\end{figure}

Figure~\ref{fig:meshes}(a) illustrates the two-to-one mesh. For even $N$, the cells are squares of side $1/N$ in $x<1/2$ and $1/(2N)$ in $x>1/2$. The largest cell diameter is $h=\sqrt{2}/N$. Each coarse edge on the interface meets two fine edges, giving $\theta=1/(2\sqrt{2})$ in \eqref{eq:face-size}. The boundary squares are scaled copies of one reference cell with finitely many exterior-side markings, as required by \eqref{eq:bdy}. The trial space uses total-degree polynomials on each cell. Boundary-cell basis polynomials contain one linear factor for each exterior side. On the remaining polynomial factor the degree is reduced by the number of these sides, which gives exactly $K_T$. There are $5N^2/2$ cells, $6N$ exterior sides, and four corner cells. With $m_k=(k+1)(k+2)/2$, the number of free coefficients is $(5N^2/2)m_k-6N(k+1)+4$. Each exterior side removes $k+1$ coefficients, and the corner condition is shared by its two sides. Interior face integrals use the actual intersection length $h_F$.

The implementation assembles a rectangular weighted residual system $\mathsf Q\mathbf c\simeq\mathbf d$, where $\mathbf c$ is the coefficient vector and $\mathbf d$ contains the load data. It factorizes the diagonally scaled normal matrix in double precision and applies two correction steps with the defect $\mathsf Q^\top(\mathbf d-\mathsf Q\mathbf c)$. For the coefficients in \eqref{eq:data}, the operator maps $\PP_j$ into $\PP_j$. The manufactured $u$ and $f$ have total degree at most five. For this polynomial example the volume and edge products have degree at most ten, including in the degree-five reproduction check. Six Gauss--Legendre nodes per coordinate (six on each edge) integrate these products exactly in exact arithmetic. Errors are reevaluated with an eight-node rule. Table~\ref{tab:results} reports the residual and the absolute density error $E_0=\norm{u-u_h}_{L^2(\Omega)}$. The tables use $R_h(u_h;f)$ for the residual, which equals $\En{u-u_h}$ when evaluated by exact integration. For consecutive grids $N_1<N_2$ the reported rate is $\log(E_{N_1}/E_{N_2})/\log(N_2/N_1)$, computed from unrounded errors.

\begin{table}[htbp]
 \centering\small
 \caption{Errors for \eqref{eq:data} on two-to-one square meshes. DOF counts the free coefficients.}
 \label{tab:results}
 \setlength{\tabcolsep}{5pt}
 \begin{tabular}{@{}rrrrrrrr@{}}
 \toprule
 $k$ & $N$ & Cells & DOF & $R_h(u_h;f)$ & Rate & $\norm{u-u_h}$ & Rate\\
 \midrule
 2 & 4 & 40 & 172 & $7.069\times10^{-1}$ & -- & $7.297\times10^{-3}$ & --\\
 2 & 8 & 160 & 820 & $3.051\times10^{-1}$ & 1.21 & $1.490\times10^{-3}$ & 2.29\\
 2 & 16 & 640 & 3,556 & $1.363\times10^{-1}$ & 1.16 & $3.377\times10^{-4}$ & 2.14\\
 2 & 32 & 2,560 & 14,788 & $6.376\times10^{-2}$ & 1.10 & $7.906\times10^{-5}$ & 2.09\\
 2 & 64 & 10,240 & 60,292 & $3.077\times10^{-2}$ & 1.05 & $1.901\times10^{-5}$ & 2.06\\
 \addlinespace[3pt]
 3 & 4 & 40 & 308 & $7.322\times10^{-2}$ & -- & $1.547\times10^{-4}$ & --\\
 3 & 8 & 160 & 1,412 & $1.571\times10^{-2}$ & 2.22 & $1.019\times10^{-5}$ & 3.92\\
 3 & 16 & 640 & 6,020 & $3.518\times10^{-3}$ & 2.16 & $9.923\times10^{-7}$ & 3.36\\
 3 & 32 & 2,560 & 24,836 & $8.241\times10^{-4}$ & 2.09 & $1.212\times10^{-7}$ & 3.03\\
 3 & 64 & 10,240 & 100,868 & $1.988\times10^{-4}$ & 2.05 & $1.532\times10^{-8}$ & 2.98\\
 \bottomrule
 \end{tabular}
\end{table}

From $N=32$ to $64$ the residual rates are $1.05$ for quadratics and $2.05$ for cubics, close to the exponents $1$ and $2$ in \eqref{eq:smooth}. The corresponding $L^2$ rates are $2.06$ and $2.98$. One additional quadratic refinement to $N=128$ gives $R_h=1.511\times10^{-2}$ and $\norm{u-u_h}=4.651\times10^{-6}$, with rates $1.03$ and $2.03$.

An independent implementation constructs faces by intersecting edge intervals, uses Legendre polynomials with boundary constraints enforced through a null space, and integrates polynomial products by Legendre moments. It differentiates the unexpanded coefficient products in \eqref{eq:pde}. Both implementations reproduce the errors in Tables~\ref{tab:results} and~\ref{tab:cut} to the displayed precision. On the $N=4$ mesh the quadratic system has full column rank $172$. With degree five, the residual for \eqref{eq:data} is $1.74\times10^{-15}$ and the $L^2$ error is $2.04\times10^{-17}$ in the reference double-precision run. The affine Poisson test gives a zero load vector for a nonzero source, as in Example~\ref{ex:p1}.

\subsection{A solution with a jump in its Hessian}

Use the same two-to-one meshes with $N=2^j$, $j\ge2$, and take $D=I$, $\mu=0$. With $\xi=1/3$, $t_+=\max(t,0)$, and $g(y)=y(1-y)$, prescribe
\begin{equation}
 q(x)=(x-\xi)_+^2-x(1-\xi)^2,\qquad
 u=q(x)g(y),\qquad f=2q(x)-2\cdot\mathbf{1}_{\{x>\xi\}}\,g(y).
 \label{eq:cut}
\end{equation}
The value and first derivatives of $u$ are continuous, and its trace is zero. Since $q''=2\cdot\mathbf{1}_{\{x>\xi\}}$ a.e., the indicated $f$ is $-\Delta u$. The jump of $u_{xx}$ across $x=\xi$ implies $u\in H^2(\Omega)\setminus H^3(\Omega)$. Every mesh cuts this line through coarse cells. The \emph{volume quadrature} is split there to integrate the two polynomial pieces. Each cut cell still carries a single trial polynomial, and the line contributes no penalty faces.

\begin{proposition}[Residual rate for \eqref{eq:cut}]\label{prop:cut}
For any fixed $k\ge2$, there are constants $0<c_k\le C_k$, independent of $N$, such that on this mesh sequence
\[
     c_k h^{1/2}\le R_h(u_h;f)\le C_k h^{1/2}
\]
for all sufficiently small $h$.
\end{proposition}
\begin{proof}
Write $H=1/N=h/\sqrt{2}$. The $N$ cut squares occupy a strip of area $H$. The piecewise Hessian is bounded, so taking $p=0$ in \eqref{eq:osc} gives $\sum_{\rm cut}e_T(u)^2\le C H$. On uncut cells the degree-two approximation estimate used in Theorem~\ref{thm:rates} gives $\sum_{\rm uncut}e_T(u)^2\le C h^2$ since the two polynomial restrictions have bounded third derivatives. The upper bound follows from \eqref{eq:best} and \eqref{eq:endpoint}.

For the lower bound take cut squares with center ordinate $y_T\in[1/4,3/4]$. On mapping each such square to $(0,1)^2$, the cut has first coordinate $\tau\in\{1/3,2/3\}$. The mapped $f$ differs in $L^\infty$ by at most $CH$ from $2q(\xi)-2g(y_T)\mathbf 1_{\{s>\tau\}}$, where $s$ is the first reference coordinate. For either cut position, the indicator $\mathbf 1_{\{s>\tau\}}$ has positive $L^2$ distance from the closed space $\PP_{k-2}$, because a polynomial agreeing with a constant on an open subset agrees with it throughout the square. The smaller of the two distances is positive. Since $\PP_{k-2}$ contains constants and $g(y_T)\ge3/16$, the distance for the mapped $f$ is bounded below uniformly for sufficiently small $H$. Returning to physical coordinates gives $\inf_{p\in\PP_{k-2}(T)}\norm{f-p}_T\ge c_k H$. There are at least $c/H$ such squares. On each, $-\Delta v_h\in\PP_{k-2}(T)$ for every trial function. Summing the squared lower bounds for the cell residuals proves the claim.
\end{proof}

\begin{table}[htbp]
 \centering\small
 \caption{Residual and $L^2$ errors for \eqref{eq:cut} on the two-to-one meshes. At $N=128$ there are $40{,}960$ cells and $243{,}460$ ($k=2$) or $406{,}532$ ($k=3$) free coefficients.}
 \label{tab:cut}
 \begin{tabular}{@{}rrrrrr@{}}
 \toprule
 $k$ & $N$ & $R_h(u_h;f)$ & Rate & $\norm{u-u_h}$ & Rate\\
 \midrule
 2 & 4 & $1.824\times10^{-1}$ & -- & $2.477\times10^{-3}$ & --\\
 2 & 8 & $9.649\times10^{-2}$ & 0.92 & $5.743\times10^{-4}$ & 2.11\\
 2 & 16 & $5.565\times10^{-2}$ & 0.79 & $1.301\times10^{-4}$ & 2.14\\
 2 & 32 & $3.489\times10^{-2}$ & 0.67 & $3.098\times10^{-5}$ & 2.07\\
 2 & 64 & $2.308\times10^{-2}$ & 0.60 & $7.473\times10^{-6}$ & 2.05\\
 2 & 128 & $1.577\times10^{-2}$ & 0.55 & $1.840\times10^{-6}$ & 2.02\\
 \addlinespace[3pt]
 3 & 4 & $6.106\times10^{-2}$ & -- & $1.399\times10^{-4}$ & --\\
 3 & 8 & $3.631\times10^{-2}$ & 0.75 & $1.749\times10^{-5}$ & 3.00\\
 3 & 16 & $2.509\times10^{-2}$ & 0.53 & $2.767\times10^{-6}$ & 2.66\\
 3 & 32 & $1.759\times10^{-2}$ & 0.51 & $4.997\times10^{-7}$ & 2.47\\
 3 & 64 & $1.243\times10^{-2}$ & 0.50 & $8.806\times10^{-8}$ & 2.50\\
 3 & 128 & $8.785\times10^{-3}$ & 0.50 & $1.570\times10^{-8}$ & 2.49\\
 \bottomrule
 \end{tabular}
\end{table}

On the finest refinement of Table~\ref{tab:cut}, the residual rates are $0.55$ for quadratics and $0.50$ for cubics, consistent with the half-order bounds in Proposition~\ref{prop:cut}. The corresponding $L^2$ error rates are $2.02$ and $2.49$.

\subsection{Nonpolynomial diffusion, drift, and solution}

On the same two-to-one grids let
\begin{equation}
 \begin{aligned}
  D(x,y)&=\alpha(x)I,\qquad \alpha(x)=1+e^x/8,\qquad
  \mu(x,y)=\tfrac14\big(\sin(\pi y),\cos(\pi x)\big)^\top,\\
  u(x,y)&=e^{x/2}\sin(\pi x)\sin(\pi y).
 \end{aligned}\label{eq:analytic}
\end{equation}
The coefficients are smooth and $\alpha>1$ on the unit square, so Proposition~\ref{prop:adj} applies. Since $\Div\mu=0$, the source from \eqref{eq:pde} is
\[
 f=-\alpha\Delta u+(\mu_1-2\alpha')u_x+\mu_2u_y-\alpha''u .
\]
Table~\ref{tab:analytic} uses six Gauss points per coordinate for assembly and eight for error evaluation. Reassembly with ten points and evaluation with twelve, as well as an independent nine-point Legendre assembly, reproduce the displayed entries. The best approximation identity \eqref{eq:best} assumes exact integration. For any computed $v_h$, let $R_{h,Q}(v_h;f)^2$ denote the quadrature approximation to $R_h(v_h;f)^2$. If their absolute difference is at most $\delta_Q(v_h)$, \eqref{eq:stability} gives $\norm{u-v_h}\le C_S\big(R_{h,Q}(v_h;f)^2+\delta_Q(v_h)\big)^{1/2}$. The rule comparisons below test sensitivity to quadrature.

\begin{table}[htbp]
 \centering\small
 \caption{Errors for the nonpolynomial data \eqref{eq:analytic} on two-to-one square meshes, with both degrees refined to $N=128$.}
 \label{tab:analytic}
 \begin{tabular}{@{}rrrrrr@{}}
 \toprule
 $k$ & $N$ & $R_h(u_h;f)$ & Rate & $\norm{u-u_h}$ & Rate\\
 \midrule
 2 & 4 & $4.841\times10^{0}$ & -- & $6.375\times10^{-2}$ & --\\
 2 & 8 & $2.301\times10^{0}$ & 1.07 & $1.516\times10^{-2}$ & 2.07\\
 2 & 16 & $1.115\times10^{0}$ & 1.05 & $3.605\times10^{-3}$ & 2.07\\
 2 & 32 & $5.472\times10^{-1}$ & 1.03 & $8.686\times10^{-4}$ & 2.05\\
 2 & 64 & $2.709\times10^{-1}$ & 1.01 & $2.127\times10^{-4}$ & 2.03\\
 2 & 128 & $1.347\times10^{-1}$ & 1.01 & $5.263\times10^{-5}$ & 2.02\\
 \addlinespace[3pt]
 3 & 4 & $8.581\times10^{-1}$ & -- & $1.946\times10^{-3}$ & --\\
 3 & 8 & $1.894\times10^{-1}$ & 2.18 & $7.789\times10^{-5}$ & 4.64\\
 3 & 16 & $4.422\times10^{-2}$ & 2.10 & $4.160\times10^{-6}$ & 4.23\\
 3 & 32 & $1.069\times10^{-2}$ & 2.05 & $6.938\times10^{-7}$ & 2.58\\
 3 & 64 & $2.630\times10^{-3}$ & 2.02 & $1.042\times10^{-7}$ & 2.73\\
 3 & 128 & $6.523\times10^{-4}$ & 2.01 & $1.412\times10^{-8}$ & 2.88\\
 \bottomrule
 \end{tabular}
\end{table}

For quadratics the last refinement gives orders $1.01$ in the residual and $2.02$ in $L^2$. For cubics the $L^2$ rate initially exceeds four and falls to $2.58$ before reaching $2.88$ on the finest refinement, where the residual rate is $2.01$. Through $N=64$ a mixed-precision check changes the five cubic $L^2$ errors by less than $5.1\times10^{-10}$ in relative terms. The check uses extended-precision defects (64 significand bits) and binary64 LU solves (53 significand bits). At $N=128$ a higher quadrature order and a separate Legendre assembly reproduce the displayed error. The last three cubic orders are $2.58$, $2.73$, and $2.88$.

\subsection{Mesh comparison and matrix conditioning}\label{sec:comparison}

To isolate the effect of mesh geometry for the solution \eqref{eq:data}, we also solve on a uniform $N$-by-$N$ square grid with the same degree, operator, and penalty formula. Both mesh families have maximum diameter $\sqrt{2}/N$. In the last row of Table~\ref{tab:grids}(a), the two-to-one mesh uses the penalty length $\ell_F=\max(H_+,H_-)$ on each interior face, where $H_+$ and $H_-$ are the adjacent square side lengths. We set $\ell_F=h_F$ on exterior faces. Every integral uses the actual subface.

Since $h_F\le\ell_F\le 2h_F$, the jump exponents in \eqref{eq:jump} give $R_\ell\le R_h\le 2^{3/2}R_\ell$ for the residual with the modified weights. The stability bound gains at most a factor $2^{3/2}$. This equivalence preserves the convergence upper bounds of Theorem~\ref{thm:rates} for the minimizer of $R_\ell$. Section~S2 of the supplementary material details the coarse--fine weight comparison.

For the solver comparison in Table~\ref{tab:grids}(b), let $\mathsf Q$ be the weighted residual matrix, $A=\mathsf Q^\top\mathsf Q$, and $M$ the $L^2$ mass matrix. The discrete stability factor $C_h=\sup_{0\ne v_h\in V_h^0}\|v_h\|/\En{v_h}$ is the square root of the largest eigenvalue of $M\mathbf v=\vartheta A\mathbf v$. We use the local monomial basis, scale by $S_{ii}=A_{ii}^{-1/2}$ and apply Jacobi-preconditioned conjugate gradients (PCG) with relative tolerance $10^{-10}$. Direct CPU times are single-thread medians of five runs on an AMD EPYC 9V74. They include formation and factorization of the scaled normal system and two residual corrections.

\begin{table}[!htb]
\centering\small
\caption{Comparison of square mesh families and solver costs. Panel (a) uses the successive refinements indicated. Panel (b) uses quadratics on the two-to-one grids with the original face lengths. CPU times measure the direct solve from the assembled residual system.}
\label{tab:grids}
\begin{tabular}{@{}lllrrr@{}}
 \toprule
 \multicolumn{6}{l}{(a) Observed $L^2$ rates for \eqref{eq:data}}\\
 $k$ & Grid & Penalty length & $4\to8$ & $8\to16$ & $16\to32$\\
 \midrule
 2 & Uniform & $h_F$ & 2.31 & 2.19 & 2.15\\
 2 & Two-to-one & $h_F$ & 2.29 & 2.14 & 2.09\\
 3 & Uniform & $h_F$ & 4.31 & 4.17 & 4.02\\
 3 & Two-to-one & $h_F$ & 3.92 & 3.36 & 3.03\\
 3 & Two-to-one & $\ell_F$ & 4.19 & 3.70 & 3.13\\
 \bottomrule
 \end{tabular}
\par\smallskip
\begin{tabular}{@{}rrrrrr@{}}
\toprule
\multicolumn{6}{l}{(b) Quadratic systems on two-to-one grids}\\
$N$ & DOF & $C_h$ & $\kappa_2(SAS)$ & PCG iterations & Direct CPU (s)\\
\midrule
4 & 172 & 0.08796 & $2.27\times10^{2}$ & 63 & 0.00117\\
8 & 820 & 0.08737 & $2.94\times10^{3}$ & 157 & 0.00471\\
16 & 3,556 & 0.08686 & $4.33\times10^{4}$ & 466 & 0.0349\\
32 & 14,788 & 0.08679 & $6.75\times10^{5}$ & 1,617 & 0.256\\
\bottomrule
\end{tabular}
\end{table}

Table~\ref{tab:grids}(a) isolates the effect of the mesh on the cubic $L^2$ error. The observed rate is near four on matching squares and near three on two-to-one squares with either choice of interface weight. Both mesh families satisfy the hypotheses of Theorem~\ref{thm:rates}, which guarantees $O(h^{k-1})$ for these data. The square-grid tests of Wang and Zhang \cite[Tables~1 and 2]{wzfp} give rates near three and four for their quadratic and cubic solutions, with different coefficients, exact solution, and discrete space. Section~\ref{sec:benchmark} compares the discretizations using common data and equal dimensions.

In panel (b), $C_h$ changes little over four levels. The scaled condition number $\kappa_2(SAS)=\kappa_2(\mathsf Q S)^2$ grows by a factor of $15.6$ on the last refinement, consistent with $h^{-4}$ growth on this quasi-uniform family. PCG takes $1{,}617$ iterations at $14{,}788$ unknowns. Section~\ref{sec:short} tests a different refinement, with the background grid fixed. At fixed polynomial degree and quadrature order, each cell and interior face on these square grids contributes a block of bounded size. Assembly work and storage for the sparse normal matrix therefore grow linearly with the combined number of cells and faces. Sparse factorization has additional fill. The timings in panel (b) include factorization and residual corrections, and the growing iteration counts quantify the cost of using diagonal preconditioning on these grids.

\subsection{Smooth data on nonconvex hexagons}\label{sec:polygon}

Use the same coefficients and solution \eqref{eq:data}. In each square of an $N$-by-$N$ partition of the unit square, keep the upper-right quarter as one cell. The other three quarters form a single L-shaped hexagon, as in Figure~\ref{fig:meshes}(b).
With $H=1/N$, the largest cell diameter is $\sqrt{2}H$. Each hexagon is star-shaped with respect to the ball of radius $H/4$ inscribed in its lower-left quarter. All interior subfaces have length $H/2$, and the boundary cells have finitely many reference shapes and marked exterior sides. These facts verify the mesh hypotheses of Theorem~\ref{thm:rates}.

For $N\ge2$, the $2N^2$ cells have $2N^2m_k-6N(k+1)+5$ free coefficients. Counting each cell once per exterior supporting line gives $6N$ such incidences. The hexagon and the quarter-square in the upper-right parent square both meet $x=1$ and $y=1$. At each of the other three corners one cell meets two exterior lines. On each of these five cells the polynomial traces share one condition at the intersection of the lines.

For integration a hexagon can be split into three squares, all using the same trial polynomial. Only edges between distinct cells contribute to the jumps. The first assembly restricts the square-grid residual matrix to this polynomial space. A second assembly uses Legendre moments on the cell interiors and the polygon edges. Both reproduce Table~\ref{tab:polygon} to the displayed precision.

\begin{table}[!htb]
 \centering\small
 \caption{Residual and $L^2$ error for \eqref{eq:data} on the hexagon--square meshes. The $N=256$ run uses quadratic elements.}
 \label{tab:polygon}
 \setlength{\tabcolsep}{3.7pt}
 \begin{tabular}{@{}rrrrrrrrr@{}}
 \toprule
 & \multicolumn{4}{c}{$k=2$} & \multicolumn{4}{c}{$k=3$}\\
 \cmidrule(lr){2-5}\cmidrule(l){6-9}
 $N$ & $R_h$ & Rate & $\norm{u-u_h}$ & Rate & $R_h$ & Rate & $\norm{u-u_h}$ & Rate\\
 \midrule
 4 & $1.088\times10^{0}$ & -- & $1.961\times10^{-2}$ & -- & $1.057\times10^{-1}$ & -- & $2.288\times10^{-4}$ & --\\
 8 & $4.735\times10^{-1}$ & 1.20 & $4.005\times10^{-3}$ & 2.29 & $2.220\times10^{-2}$ & 2.25 & $3.958\times10^{-5}$ & 2.53\\
 16 & $1.983\times10^{-1}$ & 1.26 & $9.246\times10^{-4}$ & 2.11 & $4.797\times10^{-3}$ & 2.21 & $9.254\times10^{-6}$ & 2.10\\
 32 & $8.623\times10^{-2}$ & 1.20 & $2.646\times10^{-4}$ & 1.80 & $1.084\times10^{-3}$ & 2.15 & $2.265\times10^{-6}$ & 2.03\\
 64 & $3.938\times10^{-2}$ & 1.13 & $9.483\times10^{-5}$ & 1.48 & $2.551\times10^{-4}$ & 2.09 & $5.602\times10^{-7}$ & 2.02\\
 128 & $1.868\times10^{-2}$ & 1.08 & $3.996\times10^{-5}$ & 1.25 & $6.163\times10^{-5}$ & 2.05 & $1.393\times10^{-7}$ & 2.01\\
 256 & $9.079\times10^{-3}$ & 1.04 & $1.839\times10^{-5}$ & 1.12 & -- & -- & -- & --\\
 \bottomrule
 \end{tabular}
\end{table}

The finest quadratic mesh has $131{,}072$ cells and $781{,}829$ free coefficients. We checked all seven quadratic levels in mixed precision. On the reference platform, assembly of the rectangular residual matrices and loads, defect evaluation, solution updates, and error integration used extended precision (64 significand bits). Sparse LU in binary64 (53 significand bits) supplied the initial solve and five correction solves. Both binary64 assemblies agree with the checked $L^2$ errors to ten significant digits (supplementary material, Section~S3). The errors at $N=128$ and $256$ were $3.99555579\times10^{-5}$ and $1.83928705\times10^{-5}$, giving order $1.119250$.

On the mixed meshes the finest residual and $L^2$ rates are close to $k-1$ for both degrees. The $L^2$ rates reach $1.12$ for quadratics and $2.01$ for cubics. Cubics give higher $L^2$ rates on both square meshes in Table~\ref{tab:grids}, approaching the fourth-order best-approximation rate on matching squares. Cancellation of leading error terms across congruent cells could explain the higher rate and its drop at coarse--fine interfaces.

\subsection{A comparison at equal algebraic dimension}\label{sec:benchmark}

We compare the cell least-squares method (cell LS), symmetric interior penalty Galerkin (SIPG), and least-squares weak Galerkin (LS-WG) on the first benchmark of Wang and Zhang \cite[Eq.~(5.1)]{wzfp}. On $(0,1)^2$ take $D=2I$, $\mu=0$, $u=256[x(1-x)y(1-y)]^2$, and $f=-2\Delta u$. For each degree and budget in Table~\ref{tab:budget}(a), cell LS and SIPG use identical rectangular grids, total-degree spaces, and strongly imposed boundary values. The LS-WG grid gives the same number of free coefficients. All cell aspect ratios are at most $1.25$.

\begin{table}[!htb]
 \centering\small
 \caption{Equal-dimension comparisons. (a) Poisson errors and scaled condition numbers. (b) Density errors on the two-to-one grids for \eqref{eq:data}. (c) Density-error bounds for the SIPG fields in (a), from \eqref{eq:rectbound}. $B_h$ is rounded upward. Ratios use values before display rounding.}
 \label{tab:budget}
 \begin{tabular}{@{}rrlcrr@{}}
 \toprule
 \multicolumn{6}{c}{(a) Smooth Poisson benchmark}\\
 $k$ & DOF & Method & Grid & $E_0$ & $\kappa$\\
 \midrule
 2 & 1,618 & Cell LS & $16\times 19$ & $7.57\times10^{-3}$ & $6.82\times10^{3}$\\
  &  & SIPG & $16\times 19$ & $2.37\times10^{-4}$ & $8.12\times10^{3}$\\
  &  & LS-WG & $8\times 10$ & $4.23\times10^{-3}$ & $3.58\times10^{3}$\\
 \addlinespace[2pt]
 2 & 16,798 & Cell LS & $51\times 57$ & $7.80\times10^{-4}$ & $5.17\times10^{5}$\\
  &  & SIPG & $51\times 57$ & $5.21\times10^{-6}$ & $7.70\times10^{4}$\\
  &  & LS-WG & $27\times 31$ & $1.24\times10^{-4}$ & $3.44\times10^{5}$\\
 \addlinespace[2pt]
 3 & 3,674 & Cell LS & $19\times 21$ & $1.29\times10^{-5}$ & $1.93\times10^{4}$\\
  &  & SIPG & $19\times 21$ & $4.89\times10^{-6}$ & $2.22\times10^{4}$\\
  &  & LS-WG & $11\times 11$ & $1.65\times10^{-4}$ & $3.47\times10^{5}$\\
 \addlinespace[2pt]
 3 & 23,512 & Cell LS & $45\times 54$ & $3.27\times10^{-7}$ & $4.44\times10^{5}$\\
  &  & SIPG & $45\times 54$ & $1.08\times10^{-7}$ & $1.40\times10^{5}$\\
  &  & LS-WG & $26\times 30$ & $2.58\times10^{-6}$ & $1.56\times10^{7}$\\
 \bottomrule
 \end{tabular}

\par\medskip
\begin{tabular}{@{}r rr rr@{}}
\toprule
\multicolumn{5}{c}{(b) Variable diffusion and upwind transport, \eqref{eq:data}}\\
& \multicolumn{2}{c}{$k=2$} & \multicolumn{2}{c}{$k=3$}\\
\cmidrule(lr){2-3}\cmidrule(l){4-5}
$N$ & Cell LS & Upwind/SIPG & Cell LS & Upwind/SIPG\\
\midrule
$8$ & $1.490\times10^{-3}$ & $2.260\times10^{-4}$ & $1.019\times10^{-5}$ & $5.821\times10^{-6}$\\
$16$ & $3.377\times10^{-4}$ & $1.701\times10^{-5}$ & $9.923\times10^{-7}$ & $2.754\times10^{-7}$\\
$32$ & $7.906\times10^{-5}$ & $1.452\times10^{-6}$ & $1.212\times10^{-7}$ & $1.412\times10^{-8}$\\
\bottomrule
\end{tabular}
\par\smallskip
\begin{tabular}{@{}rcrrrr@{}}
\toprule
\multicolumn{6}{c}{(c) Residual applied to the SIPG density}\\
 $k$ & Grid & $E_0$ & $R_h$ & $B_h$ & $B_h/E_0$\\
\midrule
 2 & $16\times19$ & $2.37\times10^{-4}$ & $4.482$ & $0.718350$ & $3.03\times10^{3}$\\
 2 & $51\times57$ & $5.21\times10^{-6}$ & $1.407$ & $0.211703$ & $4.06\times10^{4}$\\
 3 & $19\times21$ & $4.89\times10^{-6}$ & $2.440\times10^{-1}$ & $0.037825$ & $7.74\times10^{3}$\\
 3 & $45\times54$ & $1.08\times10^{-7}$ & $3.724\times10^{-2}$ & $0.005715$ & $5.31\times10^{4}$\\
\bottomrule
\end{tabular}
\end{table}

For the LS-WG run we implement the formulation in \cite[Eq.~(3.2)]{wzfp}, choose the weak-Hessian test degree $s=k-1$, and take both the value and the two Cartesian gradient traces to be single valued on each interior edge. The exterior value is fixed at zero and the exterior gradient trace is free. We compare the full systems before elimination of any interior unknowns. On an $n_x$-by-$n_y$ grid with $m_k=(k+1)(k+2)/2$, the cell method has $m_kn_xn_y-2(k+1)(n_x+n_y)+4$ coefficients. LS-WG has $(m_k+6k+2)n_xn_y+(k-1)(n_x+n_y)$ under these trace choices. The cell method uses the actual edge length in \eqref{eq:jump}, and LS-WG uses the cell diameter in its stabilization.

All three implementations use mapped Legendre polynomials. Cell LS and SIPG use the same orthonormal null-space basis for each exterior trace constraint. SIPG uses the usual two symmetric consistency terms with the averaged diffusive flux on each interior edge \cite{abcm}. Its jump penalty is $4(k+1)^2(n^\top Dn)/h_n$, where $n$ is a unit normal and $h_n$ is the smaller neighboring cell width in that direction. We report the scalar-field error $E_0=\norm{u-u_h}_{L^2(\Omega)}$, taking $u_h$ to be the interior component for LS-WG. The condition number is $\kappa=\kappa_2(SAS)$ with $S_{ii}=A_{ii}^{-1/2}$. Here $A$ is the stiffness matrix for SIPG and the normal matrix for each least-squares method.

In Table~\ref{tab:budget}(a), the cell LS $L^2$ error is about $2.6$ to $150$ times the SIPG error. SIPG also gives smaller errors than LS-WG at all four budgets. Its scaled condition number is smaller than that of cell LS at the finer budget for each degree and larger at the coarser budget. Comparing the two least-squares methods, LS-WG gives the smaller error at degree two and cell LS at degree three. Six- and eight-point Gauss rules give the same displayed values.

Panel (c) evaluates $R_h(v;f)$ for the four SIPG fields $v$ in panel (a). It uses the full source, the jumps of the value and both gradient components, and the exterior trace. We form $B_h$ from \eqref{eq:rectbound} with $\nu=2$ and the actual rectangle dimensions, substituting $3.14159265<\pi$ in the denominators and rounding the bound upward for display. Section~S5 of the supplementary material gives two exact-integration procedures and a rational enclosure for each squared residual. The published enclosures suffice to check the rounding of the four bounds. Repeating the cell integrals for these particular fields requires their full polynomial coefficients, which are not included in the preprint. The bounds require only the computed field, the data and the mesh. The known density gives the effectivity $B_h/E_0$, which ranges from about $3.0\times10^3$ to $5.3\times10^4$. On the common trial space the cell least-squares solution minimizes $R_h$, although the SIPG field has the smaller measured $E_0$ at each budget.

We also tested the divergence-form method with the variable diffusion and nonzero drift \eqref{eq:data}, using the two-to-one meshes and the trial space as in Table~\ref{tab:results}. We use SIPG for diffusion, the conservative volume term $-(bu_h,\nabla v_h)_T$, and the upwind flux $(b\cdot n)u_h^{\rm up}$ for transport. Table~\ref{tab:budget}(b) gives the absolute $L^2$ errors for each grid. At $N=32$ the cell LS error is about $54$ times the upwind/SIPG error for quadratics and $8.6$ times for cubics. These comparisons use the same grid and space within each degree. Section~S4 of the supplementary material compares the two quadrature orders at all three mesh sizes.

\subsection{Anisotropic and variable diffusion in three dimensions}\label{sec:cube}

On $\Omega=(0,1)^3$ use the solution $u=64\prod_{i=1}^3x_i(1-x_i)$ in the three tests of Table~\ref{tab:cube}. For constant diffusion the drift is $\mu=(1,-1,1)^\top/4$ and the source is $f=-D:\nabla^2u+\mu\cdot\nabla u$. We compare $D=\operatorname{diag}(1,2,3)$ and $D=\operatorname{diag}(1,1,5)$. The minimum of $|I-\gamma D|_{\rm F}^2$ over $\gamma>0$ is $3-(\operatorname{tr}D)^2/|D|_{\rm F}^2$. The respective minima are $3/7$ and $32/27$. The second tensor therefore lies outside the scalar Cordès criterion $\min_{\gamma>0}|I-\gamma D|_{\rm F}<1$. Proposition~\ref{prop:adj} applies to both tensors.

\begin{table}[!htb]
 \centering\small
 \caption{Quadratic elements on the cube for two constant diffusion tensors and one variable diffusion and drift. Rates use the actual ratios of successive mesh sizes.}
 \label{tab:cube}
 \begin{tabular}{@{}rrrrrrr@{}}
 \toprule
 $N$ & Cells & DOF & $R_h(u_h;f)$ & Rate & $\norm{u-u_h}$ & Rate\\
 \midrule
 \multicolumn{7}{l}{$D=\operatorname{diag}(1,2,3)$}\\
 4 & 64 & 200 & $1.270\times10^{1}$ & -- & $1.769\times10^{-1}$ & --\\
 8 & 512 & 3,096 & $4.967\times10^{0}$ & 1.35 & $5.315\times10^{-2}$ & 1.74\\
 16 & 4,096 & 32,312 & $2.121\times10^{0}$ & 1.23 & $1.103\times10^{-2}$ & 2.27\\
 20 & 8,000 & 66,312 & $1.646\times10^{0}$ & 1.14 & $6.582\times10^{-3}$ & 2.31\\
 \midrule
 \multicolumn{7}{l}{$D=\operatorname{diag}(1,1,5)$}\\
 4 & 64 & 200 & $1.508\times10^{1}$ & -- & $2.078\times10^{-1}$ & --\\
 8 & 512 & 3,096 & $5.838\times10^{0}$ & 1.37 & $7.865\times10^{-2}$ & 1.40\\
 16 & 4,096 & 32,312 & $2.502\times10^{0}$ & 1.22 & $1.739\times10^{-2}$ & 2.18\\
 20 & 8,000 & 66,312 & $1.946\times10^{0}$ & 1.13 & $1.046\times10^{-2}$ & 2.28\\
 \midrule
 \multicolumn{7}{l}{Variable $D$ and $\mu$}\\
 4 & 64 & 200 & $1.303\times10^{1}$ & -- & $1.655\times10^{-1}$ & --\\
 8 & 512 & 3,096 & $5.061\times10^{0}$ & 1.36 & $5.011\times10^{-2}$ & 1.72\\
 16 & 4,096 & 32,312 & $2.153\times10^{0}$ & 1.23 & $1.057\times10^{-2}$ & 2.25\\
 20 & 8,000 & 66,312 & $1.670\times10^{0}$ & 1.14 & $6.335\times10^{-3}$ & 2.29\\
 24 & 13,824 & 118,360 & $1.365\times10^{0}$ & 1.11 & $4.183\times10^{-3}$ & 2.28\\
 \bottomrule
 \end{tabular}
\end{table}

For the variable-coefficient test, $D$ is diagonal with $D_{ii}=i+x_i^2/8$ and $\mu=(1+x_1,-1+2x_2,1-x_3)^\top/4$. We generate $f$ from the coefficient products in \eqref{eq:pde}. Three Gauss points per coordinate integrate the polynomial tests exactly, and a four-point reassembly reproduces the displayed values. On the last variable-coefficient refinement the measured orders are $1.11$ in residual and $2.28$ in $L^2$. Section~S6 of the supplementary material gives the expanded operator and its quadrature check.

\subsection{Residual-driven refinement at the Hessian jump}\label{sec:adaptive}

Return to \eqref{eq:cut} with $k=3$, starting both runs on the same uniform $4$-by-$4$ square grid. In the adaptive run, order cells by decreasing $\eta_T^2$ from Section~\ref{sec:stability} and mark the first cells accounting for at least half the total, including ties at the cutoff. Split each marked square into four and refine neighbors as needed to keep a two-to-one bound on adjacent side lengths. Only the computed residual enters marking. As in Table~\ref{tab:cut}, volume integrals split at the jump. The control refines every cell at each step (supplementary material, Section~S7).

\begin{table}[!htb]
 \centering\small
 \caption{First computed meshes satisfying $R_h\le\tau$. Each uniform grid has $N$ cells per side. The $L^2$ error is $E_0=\norm{u-u_h}$.}
 \label{tab:adaptive}
 \setlength{\tabcolsep}{4.2pt}
 \begin{tabular}{@{}rrrrrrrr@{}}
 \toprule
 & \multicolumn{4}{c}{Uniform refinement} & \multicolumn{3}{c}{Residual marking}\\
 \cmidrule(lr){2-5}\cmidrule(l){6-8}
 $\tau$ & $N$ & DOF & $R_h$ & $E_0$ & DOF & $R_h$ & $E_0$\\
 \midrule
 $0.030$ & 16 & 2,308 & $2.51\times10^{-2}$ & $2.80\times10^{-6}$ & 908 & $2.66\times10^{-2}$ & $7.78\times10^{-5}$\\
 $0.020$ & 32 & 9,732 & $1.76\times10^{-2}$ & $4.95\times10^{-7}$ & 1,228 & $1.90\times10^{-2}$ & $4.06\times10^{-6}$\\
 $0.015$ & 64 & 39,940 & $1.24\times10^{-2}$ & $8.82\times10^{-8}$ & 2,480 & $1.38\times10^{-2}$ & $3.95\times10^{-6}$\\
 \bottomrule
 \end{tabular}
\end{table}

Table~\ref{tab:adaptive} shows that residual marking first meets the tolerance $\tau=0.015$ with $2{,}480$ coefficients and $E_0=3.95\times10^{-6}$. Uniform refinement first meets it with $39{,}940$ coefficients and $E_0=8.82\times10^{-8}$. At a comparable size, the uniform $16\times16$ grid has $2{,}308$ coefficients and a smaller $L^2$ error, $E_0=2.80\times10^{-6}$, while its residual $2.51\times10^{-2}$ exceeds the tolerance. For the uniform $N=64$ row, the explicit Poisson factor in \eqref{eq:squarebound} is $3/(2\pi^2)+2/64^2\simeq0.15247$. Multiplying by the residual before rounding gives an $L^2$ upper bound of approximately $1.90\times10^{-3}$. The ratio of the explicit upper bound to the actual error increases from $5.47\times10^3$ at $N=32$ to $2.15\times10^4$ at $N=64$. On this refinement the residual has observed order $0.50$ and the density error has order $2.49$. At the two crossings of this tolerance, the raw ratios $R_h/E_0$ are $3.49\times10^3$ for residual marking and $1.41\times10^5$ for uniform refinement. Under exact integration the marking criterion targets the energy error, since $\En{u-u_h}=R_h(u_h;f)$.

\begin{figure}[htbp]
\centering
\includegraphics[width=0.82\linewidth]{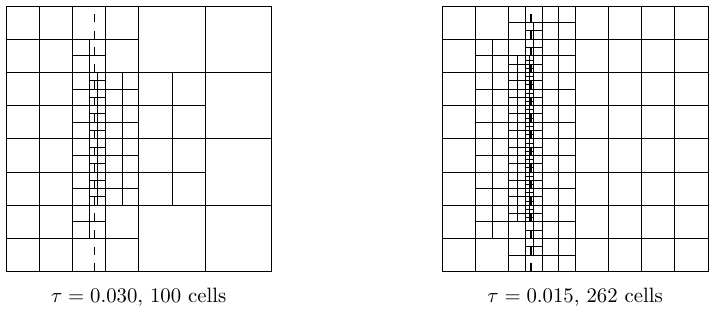}
\caption{First residual-marked meshes reaching the two indicated tolerances from Table~\ref{tab:adaptive}. The dashed line marks the jump in the Hessian at $x=1/3$}
\label{fig:adaptive}\end{figure}

The marked meshes in Figure~\ref{fig:adaptive} concentrate cells along the jump. To see its contribution, let $\Pi_T f$ be the $L^2(T)$ projection onto $\PP_{k-2}(T)$. Since $-\Delta(u_h|_T)\in\PP_{k-2}(T)$, orthogonality gives
\[
 \norm{f+\Delta(u_h|_T)}_T^2
 =\norm{f-\Pi_T f}_T^2+\norm{\Pi_T f+\Delta(u_h|_T)}_T^2 .
\]
The first term depends only on the data and the cell. It gives the cut-cell lower bound in Proposition~\ref{prop:cut}. Between the first marked meshes reaching $\tau=0.020$ and $0.015$, the number of unknowns grows from $1{,}228$ to $2{,}480$, while $E_0$ falls from $4.06\times10^{-6}$ to $3.95\times10^{-6}$, a reduction of $2.7\%$. On those same meshes the sum of $\|f-\Pi_T f\|_T^2$ over cut cells accounts for $94.75\%$ and $90.89\%$ of the respective $R_h^2$ values. The decrease in this data term accounts for $99.0\%$ of the decrease in $R_h^2$ between the two meshes.

At the same $N$, the uniform mesh and the two-to-one mesh of Table~\ref{tab:cut} have identical cells along $x=1/3$. For $k=3$ and $N=16,32,64$, the sum of this first term over those cells accounts for more than $99\%$ of $R_h^2$ on both mesh families, reaching $99.98\%$ on the uniform $N=64$ grid. Marking uses the full indicators $\eta_T$, including the jump terms. Theorem~\ref{thm:stability} bounds $E_0$ from above. Optimality of adaptive least-squares algorithms requires a separate analysis. Carstensen and Park \cite{cp} prove such a result for a first-order system with a different marking strategy.

For a fitted control, use the same solution \eqref{eq:cut} and degree $k=3$ on uniform square grids with $N=6,12,24,48$. The jump lies on the grid line $x=1/3$. The observed residual rates are $2.07$, $2.03$, and $2.02$ in two independent assemblies. For every $N$ divisible by three, the cubic residual on this family satisfies matching bounds of order $h^2$. The piecewise $H^4$ bound \eqref{eq:smooth} gives the upper estimate because $u$ is polynomial on each side. On every right-hand square of side $H=1/N$, the quadratic part of $f$ is $2(x^2+y^2)$, whereas $-\Delta v_h\in\PP_1(T)$. Let $\psi(s)=s^2-s+1/6$, the part of $s^2$ orthogonal to affine functions on $(0,1)$, so $\int_0^1\psi(s)^2\dd s=1/180$. In coordinates $(x,y)=a_T+H(s,t)$ based at the lower-left vertex $a_T$, the component of $f$ orthogonal to affine functions is $2H^2(\psi(s)+\psi(t))$. The area element is $H^2\dd s\,\dd t$. Since $\psi$ has zero mean, the cross term integrates to zero and
\[
 \inf_{p\in\PP_1(T)}\norm{f-p}_T^2
    =4H^6\int_0^1\!\int_0^1 (\psi(s)+\psi(t))^2\dd s\,\dd t
    =\frac{2H^6}{45}.
\]
The local $L^2(T)$ distance is therefore $H^3\sqrt{2/45}$. Summing the squared distances over the $2N^2/3$ right-hand cells gives $R_h(u_h;f)^2\ge4H^4/135$, hence $R_h(u_h;f)\ge 2H^2/\sqrt{135}$. On the same fitted grids each restriction of $u=q(x)g(y)$ is a polynomial of total degree at most four. For $k\ge4$ the exact solution thus belongs to $V_h^0$ and its discrete residual vanishes in exact arithmetic by \eqref{eq:best}.

\subsection{Galerkin solvability at a critical drift}\label{sec:drift}

On the mesh of Example~\ref{ex:coarsedrift}, keep $D=I$ and $\mu=-\beta(x,y)^\top$. Take $u=30x(1-x)y(1-y)$ and $f_\beta=\LL u$ so that $\norm{u}=1$ for every $\beta$. The restrictions of $\phi$ to the lower and upper triangles, extended by zero, give a basis $p,q$ of the broken quadratic space. Both cell LS and the divergence-form interior penalty method use these two degrees of freedom. Write $a_\beta=a_{\rm G}(\phi,\phi)$.

For SIPG take the diffusion penalty $4(k+1)^2/h_n$ with $k=2$ and normal height $h_n=2|T|/|F|=1/\sqrt{2}$ on the diagonal $F$. The upwind drift flux vanishes on $F$ because the drift is tangent to it. Direct integration in the basis $p,q$ gives
\[
 K_{\rm SIPG}=\tfrac12a_\beta I+\tfrac{536}{15}
       \begin{pmatrix}1&-1\\-1&1\end{pmatrix},
 \qquad A_{\rm LS}=\tfrac{28\beta^2}{45}I+\tfrac1{15}
       \begin{pmatrix}164&76\\76&164\end{pmatrix}.
\]
The two SIPG load entries are equal, with sum $(f_\beta,\phi)=8-3\beta/7$. At $\beta=30$ the SIPG matrix annihilates $(1,1)^\top$, the coefficient vector of $\phi=p+q$, while the load pairing with $\phi$ equals $-34/7$. Both Galerkin matrices are singular and neither system has a solution for this load. The least-squares eigenvalues at the same drift are $8488/15$ and $576$. Its right-hand entries are both $31\beta^2/21-2\beta$, so its two coefficients agree. In particular the least-squares solution lies in the one-dimensional conforming subspace throughout this experiment.

\begin{table}[htbp]
 \centering\small
 \caption{Two-triangle drift test with $\|u\|_{L^2}=1$. The last two columns give $L^2$ errors. The conforming and SIPG solutions coincide at the listed nonsingular parameters. At $\beta=0$ the basis functions $p,q$ are harmonic on their respective triangles, so the cell LS load vanishes. Thus $u_h=0$ and its $L^2$ error is exactly $1$.}
 \label{tab:drift}
 \begin{tabular}{@{}rrrr@{}}
 \toprule
 $\beta$ & $a_\beta$ & Conforming / SIPG & Cell LS\\
 \midrule
 0 & 5.3333 & 0.4309 & 1.0000\\
 27 & 0.5333 & 3.7938 & 0.2832\\
 29.7 & 0.0533 & 38.3436 & 0.2819\\
 30 & 0.0000 & no solution & 0.2818\\
 30.3 & -0.0533 & 38.4566 & 0.2817\\
 33 & -0.5333 & 3.9064 & 0.2810\\
 \bottomrule
 \end{tabular}
\end{table}

The exact density $u$ is fixed as $\beta$ varies. At $\beta=30$ the cell LS approximation has relative $L^2$ error $0.2818$. For $\beta$ near $30$ the conforming coefficient is $(8-3\beta/7)/a_\beta$, so its magnitude grows as $|30-\beta|^{-1}$. Table~\ref{tab:drift} shows the same loss of accuracy for SIPG and bounded errors for cell LS. At zero drift the two Galerkin solutions are more accurate. The coarse-grid advantage near the singular parameter concerns solvability and sensitivity to drift. The bound in Theorem~\ref{thm:stability} still depends on the coefficients through backward regularity. The equal-dimension smooth-data comparisons of Section~\ref{sec:benchmark} favor SIPG in $L^2$ accuracy.

For the conforming mesh family of Proposition~\ref{prop:critical}, Table~\ref{tab:critical} encloses one singular parameter per mesh. We assemble stiffness, drift, and mass by exact polynomial moments and check $G+G^\top=-2M$. Floating-point generalized eigenvalues suggest intervals. For each reported open interval the determinant of $K+\beta G$ is positive at the left endpoint and negative at the right, as verified by integer elimination after clearing denominators. The sign change certifies existence. The proof of Proposition~\ref{prop:critical} applies to every real singular parameter, independently of which zero an interval contains.

\begin{table}[htbp]
 \centering\small
 \caption{Critical drifts for conforming quadratics. The side length is $H=1/N$. For open intervals the last column uses the midpoint.}
 \label{tab:critical}
 \begin{tabular}{@{}rrrr@{}}
 \toprule
 $N$ & Free coefficients & Enclosure for $\beta$ & $H^2\beta$\\
 \midrule
 1 & 1 & $30$ (exact) & 30.00\\
 2 & 9 & $(95.76,\,95.77)$ & 23.94\\
 3 & 25 & $(202.83,\,202.84)$ & 22.54\\
 4 & 49 & $(350.57,\,350.58)$ & 21.91\\
 6 & 121 & $(768.64,\,768.65)$ & 21.35\\
 8 & 225 & $(1352.16,\,1352.17)$ & 21.13\\
 \bottomrule
 \end{tabular}
\end{table}

\subsection{Short subfaces at fixed coarse-cell size}\label{sec:short}

Use the coefficients and smooth density in \eqref{eq:data} with $k=2$. In a fixed $4\times4$ grid of squares of side $H=1/4$, replace the interior square $[1/2,3/4]^2$ by $m^2$ congruent squares. The shortest coarse--fine intersection has length $H/m$. Write $H_T$ for the side length of a square and define $\rho_m=\min_{F=T\cap T'} h_F/\max(H_T,H_{T'})$ over interior subfaces. Then $\rho_m=1/m$. The ratio to the larger cell \emph{diameter} is $\rho_m/\sqrt{2}$. The cells retain the same shape, although the constant $\theta$ in \eqref{eq:face-size} has no positive lower bound along this sequence.

Let $C_h=\sup_{0\ne v_h\in V_h^0}\|v_h\|/\En{v_h}$. As in Section~\ref{sec:comparison}, we compute it from the mass and normal matrices and report $\kappa_2(SAS)$ for the diagonally scaled local monomial basis. Section~S8 of the supplementary material reports the quadrature, Legendre-moment and dense spectral checks.

\begin{table}[htbp]
\centering\small
\caption{Quadratic cell LS with one subdivided square. The coarse grid is fixed as the ratio $\rho_m$ decreases. $C_h$ is the optimal factor on the discrete space, and $E_0=\|u-u_h\|$.}
\label{tab:short}
\begin{tabular}{@{}rcrrrrr@{}}
\toprule
$m$ & $\rho_m$ & DOF & $C_h$ & $\kappa_2(SAS)$ & $R_h$ & $E_0$\\
\midrule
1 & $1$ & 52 & 0.09265 & $3.89\times10^1$ & 1.045 & 0.01341\\
2 & $1/2$ & 70 & 0.08758 & $1.05\times10^2$ & 1.048 & 0.01247\\
4 & $1/4$ & 142 & 0.08507 & $1.23\times10^3$ & 1.051 & 0.01177\\
8 & $1/8$ & 430 & 0.08341 & $1.99\times10^4$ & 1.056 & 0.01155\\
16 & $1/16$ & 1,582 & 0.08214 & $3.14\times10^5$ & 1.060 & 0.01157\\
32 & $1/32$ & 6,190 & 0.08114 & $4.78\times10^6$ & 1.063 & 0.01169\\
\bottomrule
\end{tabular}
\end{table}

On these six grids $C_h$ stays between $0.0811$ and $0.0927$. At $m=32$ the scaled condition number reaches $4.78\times10^6$ at $6{,}190$ unknowns on the fixed background grid. The iteration counts in Table~\ref{tab:grids}(b) belong to the globally refined two-to-one family. The residual increases slightly as the coarse--fine jump weights change, and the density error levels off with most of the domain still coarse. Theorem~\ref{thm:stability} supplies the uniform upper estimate on the full broken space. Its restriction to $V_h^0$ implies $C_h\le C_S$. Table~\ref{tab:short} measures only this discrete norm ratio.

\subsection{Time and location of exit for two absorbed diffusions}\label{sec:ou}

On $(0,1)^2$ a unit source represents particles started from the uniform probability density and killed at the boundary. We test two drift and diffusion pairs without prescribing an exact density. On a uniform mesh of squares of side $H=1/N$, the quadratic cell solution gives the mean exit time $\bar\tau_h=\int_\Omega u_h\dd x$. For each boundary side $s$ we integrate the outward cell flux $Q_{s,h}=\int_s(\mu u_h-D\nabla u_h)\cdot n\dd s$. These raw fluxes approximate the exit probabilities. Their sum $Q_{\partial,h}$ can differ from the exact value one.

The density bound also controls the error in the mean time. For a normalized initial law, $\bar\tau=\int_\Omega u\dd x$, so Cauchy--Schwarz and Theorem~\ref{thm:stability} give
\[
 |\bar\tau-\bar\tau_h|
 \le |\Omega|^{1/2}\norm{u-u_h}
 \le |\Omega|^{1/2} C_S R_h(u_h;f).
\]
Here $|\Omega|=1$. A side-exit probability uses a boundary derivative of the density. For that observable we compare the integrated forward flux directly with an independent backward solution in the anisotropic test.

For the Ornstein--Uhlenbeck process in Table~\ref{tab:ou}(a), $D=I$ and the drift $\mu(x)=-4(x-(1/2,1/2)^\top)$ pulls particles toward the center. Here $U=2\sqrt{2}<\sqrt{\lambda_1}$, so \eqref{eq:driftsquare} gives an explicit density-error bound $C_\mu(H)R_h$. The column $I_h=(\sum_T d_T^2/|T|)^{1/2}$ measures the flux imbalance in Corollary~\ref{cor:flux}. Minimizing each stored quadratic over its closed cell gives $\|u_h^-\|=0$ on all four grids. At $N=32$ the computed mean time is $0.04290$ and the total outward flux is $0.99826$. Section~S9 of the supplementary material describes the cellwise minimum and flux calculations and reports their aggregate diagnostics on all four grids.

For Table~\ref{tab:ou}(b), take $D=\operatorname{diag}(1,4)$ and $\mu=(4,0)^\top$. Diffusion acts more rapidly in the vertical direction, while drift favors the right exit over the left. We obtain independent references from the backward operator $\BB=-\partial_{xx}-4\partial_{yy}-4\partial_x$. The mean lifetime solves $\BB z=1$ with zero boundary values. Each side-exit probability solves $\BB q_s=0$ with boundary values one on side $s$ and zero on the other open sides. Averaging over the square gives the quantities compared with the forward solution. Sections~S9 and S10 of the supplementary material derive the reference series and truncation bounds and compare the exit observables across refinements.

\begin{table}[htbp]
\centering\small
\caption{Absorbing diffusions with a uniform initial law. Panel (a) reports density-error and cell-balance diagnostics. Panel (b) compares the forward occupation integral and unnormalized boundary fluxes with independent backward references.}
\label{tab:ou}
\begin{tabular}{@{}rrrrrr@{}}
\toprule
\multicolumn{6}{l}{(a) Ornstein--Uhlenbeck drift, isotropic diffusion}\\
$N$ & DOF & $R_h$ & $C_\mu(H)R_h$ & $I_h$ & $Q_{\partial,h}$\\
\midrule
4 & 52 & 0.57569 & 0.74910 & 0.44023 & 0.74845\\
8 & 292 & 0.29115 & 0.19872 & 0.20110 & 0.95720\\
16 & 1,348 & 0.15145 & 0.07837 & 0.10652 & 0.99182\\
32 & 5,764 & 0.07964 & 0.03672 & 0.05679 & 0.99826\\
\midrule
\multicolumn{6}{l}{(b) Constant horizontal drift, anisotropic diffusion}\\
$N$ & DOF & $\bar\tau_h$ & $Q_{L,h}$ & $Q_{R,h}$ & $Q_{\partial,h}$\\
\midrule
4 & 52 & 0.0078359 & 0.10322 & 0.04326 & 0.53715\\
8 & 292 & 0.0122784 & 0.10851 & 0.13578 & 0.86001\\
16 & 1,348 & 0.0136113 & 0.10381 & 0.16827 & 0.96451\\
32 & 5,764 & 0.0139215 & 0.10143 & 0.17779 & 0.99155\\
64 & 23,812 & 0.0139934 & 0.10068 & 0.18028 & 0.99809\\
\multicolumn{2}{l}{Backward reference} & 0.0140156 & 0.10038 & 0.18102 & 1\\
\bottomrule
\end{tabular}
\end{table}

\begin{figure}[tbp]
\centering
\includegraphics[width=0.98\linewidth]{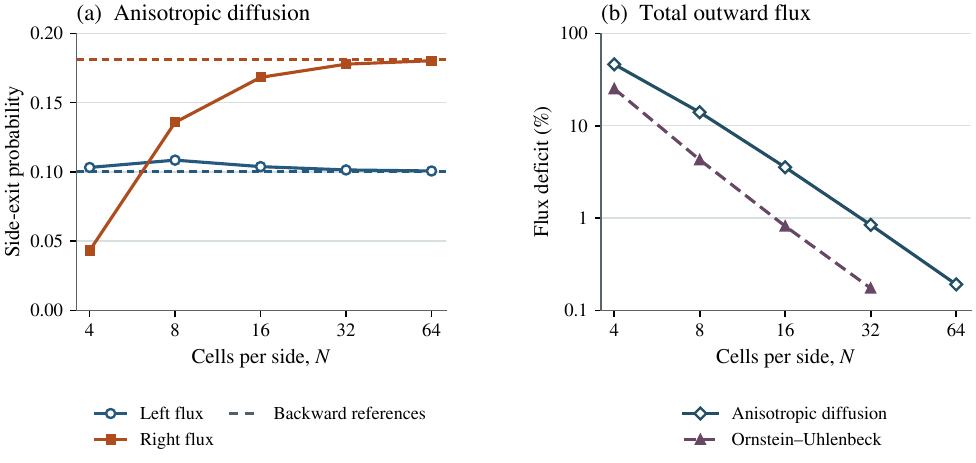}
\caption{Exit diagnostics for a unit initial mass on $N\times N$ square meshes. (a) The two unnormalized side fluxes for the anisotropic diffusion. The horizontal lines are independent backward exit probabilities. (b) The deficit in total outward flux, $100(1-Q_{\partial,h})$, for the anisotropic and Ornstein--Uhlenbeck diffusions. The vertical scale in (b) is logarithmic.}
\label{fig:exit}
\end{figure}

Figure~\ref{fig:exit} shows the reversal of the two side probabilities on the coarsest forward mesh. All four finer grids recover the larger right-exit probability. At $N=64$ the mean time differs from the backward reference by $0.16\%$. On the finest grids of panels (a) and (b), the total outward flux falls short of the unit input by $1.74\times10^{-3}$ and $1.91\times10^{-3}$, respectively. Adjacent cells have independent normal flux traces. Both their interior jumps and the cellwise balance defects enter the total flux error.

\Needspace{8\baselineskip}
\section{Conclusion}\label{sec:conclusion}

A single forward solve gives an occupation density, a mean exit time and the flux through each absorbing side. The mean time inherits the density residual bound. For the anisotropic diffusion, the backward references give a separate check on the boundary fluxes. They detect the wrong ordering of the side probabilities on the coarsest mesh even though the least-squares system is uniquely solvable there. On the $64\times64$ mesh the mean time is within $0.16\%$ of its reference, and the raw total outward flux is $0.99809$ for a unit input.

Backward Dirichlet regularity gives a mesh-independent density bound for any piecewise $H^2$ approximation, including a density computed with a different method. Under the standing coefficient assumptions, convexity suffices for this regularity in two and three dimensions. The scalar cell system stays positive definite without a mesh-size threshold. On the specified triangular family the unstabilized conforming quadratic system in the original density variable is singular at inward drifts of order $h^{-2}$. The square-domain formulas provide explicit stability factors for identity diffusion with the stated bound on drift on square cells, and for drift-free scalar diffusion on rectangular cells. The short-subface and solver tests quantify how the conditioning can deteriorate while the density stability factor stays bounded.

Under the additional approximation conditions, boundary-preserving polynomials give convergence for all $L^2$ sources. For smooth solutions the guaranteed exponent $k-1$ is sharp for the residual. The finest observed density-error orders on the hexagon--square family are $1.12$ and $2.01$ for degrees two and three. At a Hessian jump the residual has order $h^{1/2}$ on the specified cut meshes and $h^2$ for cubics on the fitted grid. Residual marking reaches the prescribed residual tolerance with fewer unknowns, although uniform refinement gives smaller density errors at comparable dimension. On the smooth Poisson benchmark, SIPG gives smaller $L^2$ errors at all four matched dimensions. Applying the residual to each SIPG solution gives a guaranteed upper bound whose size can be checked against the measured error.

The numerical rates leave open a matching $L^2$ lower bound on the hexagon--square family, an explanation for the higher rates on matching squares, and the limiting three-dimensional $L^2$ rates. Other open questions are a preconditioner with mesh-independent convergence, general discrete positivity, and a single-valued conservative numerical flux.

\section*{Declaration of competing interest}
The author declares no competing interests.

\section*{Funding}
This research received no specific funding.

\section*{Data availability}
The numerical results supporting the findings of this study are reported in the manuscript and its supplementary material. 

\begingroup
\small
\urlstyle{same}

\endgroup
\clearpage
\newgeometry{margin=0.88in,headheight=14pt}
\setcounter{section}{0}
\renewcommand{\thesection}{S\arabic{section}}
\setlength{\parindent}{0pt}
\setlength{\parskip}{3.5pt}
\setlength{\emergencystretch}{1.7em}
\fontsize{10}{12}\selectfont
\setlength{\abovedisplayskip}{10pt plus 2pt minus 5pt}
\setlength{\belowdisplayskip}{10pt plus 2pt minus 5pt}
\setlength{\abovedisplayshortskip}{0pt plus 3pt}
\setlength{\belowdisplayshortskip}{6pt plus 3pt minus 3pt}
\renewcommand{\small}{\fontsize{9}{11}\selectfont}
\renewcommand{\large}{\fontsize{12}{14}\selectfont}
\renewcommand{\Large}{\fontsize{14.4}{18}\selectfont}
\renewcommand{\LARGE}{\fontsize{17.28}{22}\selectfont}
\definecolor{ink}{HTML}{183648}
\fancyhf{}
\fancyhead[L]{\small\textcolor{ink}{Stationary Fokker--Planck equation with absorbing boundaries}}
\fancyhead[R]{\small Supplementary material}
\fancyfoot[L]{\small Chunmei Wang}
\fancyfoot[R]{\small\thepage}
\pagestyle{fancy}
\pdfbookmark[0]{Supplementary material}{supplementary-material}
\thispagestyle{plain}
{\small\bfseries\color{ink} Supplementary material\par}
{\LARGE\bfseries Numerical experiments and verification\par}
{\large Discontinuous least-squares finite elements for the stationary Fokker--Planck equation with absorbing boundaries\par}
Chunmei Wang \enspace$\cdot$\enspace Department of Mathematics, University of Florida, Gainesville, FL 32611, USA\\
\href{mailto:chunmei.wang@ufl.edu}{chunmei.wang@ufl.edu}

\section{Discrete fields, manufactured data and quadrature}\label{s1}
The experiments approximate an occupation density \(u\) with zero trace. In dimension \(d\), set
\[
 \mathcal L v=\nabla\cdot J(v),\qquad J(v)=(\mu-\operatorname{Div}D)v-D\nabla v,
 \qquad (\operatorname{Div}D)_i=\sum_j\partial_jD_{ij}.
\]
Each cell supports one total-degree polynomial of degree \(k\), with its entire trace fixed to zero on exterior faces. For any piecewise \(H^2\) field \(v\), including a field produced by another discretization, the measured residual is
\[
 R_h^2=\sum_T\norm{f-\mathcal L_Tv}_T^2+
 \sum_{F\ {\rm int/ext}}h_F^{-3}\norm{[v]}_F^2+
 \sum_{F\ {\rm int}}h_F^{-1}\norm{[\nabla v]}_F^2.
\]
On an exterior face \([v]=v\). An interior normal is fixed once per face, and the full Cartesian gradient enters its jump. \(h_F\) is the diameter of the actual intersection. The density error is \(E_0=\norm{u-v}_{L^2(\Omega)}\). Two consecutive mesh parameters \(N_a<N_b\) give the order \(\log(E_a/E_b)/\log(N_b/N_a)\). Orders are calculated before the errors are rounded for display.

\textbf{Square meshes.} The unit square is divided into squares of side \(1/N\) on the left half and \(1/(2N)\) on the right. For even \(N\), the cell and free-coefficient counts are \(5N^2/2\) and \((5N^2/2)m_k-6N(k+1)+4\), with \(m_k=(k+1)(k+2)/2\). Uniform grids have \(N^2m_k-4N(k+1)+4\) free coefficients for \(N\ge2\). A boundary-adapted basis includes a linear factor for each distinct exterior supporting line.

\textbf{Tables 1--3.} The three cases on the same two-to-one meshes use \(f=\mathcal Lu\).
\begin{itemize}\setlength{\itemsep}{1pt}
\item For smooth polynomial data, \(D_{11}=1+x^2/8,\ D_{22}=1+y^2/8,\ D_{12}=D_{21}=xy/16\), \(\mu=(x,-y)^\top/4\), and \(u=x(1-x)y(1-y)(1+x+2y)\).
\item For the Hessian jump, \(D=I,\ \mu=0,\ \xi=1/3,\ g(y)=y(1-y)\), \(q(x)=(x-\xi)_+^2-x(1-\xi)^2\), and \(u=qg\).
The source \(f=2q-2\mathbf1_{\{x>\xi\}}g\) is integrated separately on each side of the cut within a cell. A cut adds no discrete face.
\item The analytic case uses \(D=(1+e^x/8)I,\ \mu=(\sin(\pi y),\cos(\pi x))^\top/4\) and \(u=e^{x/2}\sin(\pi x)\sin(\pi y)\).
\end{itemize}
The primary assembly uses shifted, centered monomials and six Gauss--Legendre points per coordinate or edge. Error evaluation uses eight. Six points integrate the polynomial pieces of the first two tests exactly in exact arithmetic. The independent assembly intersects edge intervals, uses a Legendre basis with a null space for each boundary constraint, and differentiates the coefficient products. It uses Legendre moments for polynomial data. For the analytic case it uses nine-point volume quadrature, and a separate Gauss calculation uses ten points for assembly and twelve for evaluation. A polynomial check gives an identically zero broken Green-identity defect with nonzero face terms. On the coarsest quadratic grid the rectangular residual matrix has rank 172, equal to its number of columns. A degree-five reproduction test gives a residual of \(1.735\,10^{-15}\) and a density error of \(2.044\,10^{-17}\). Agreement for analytic data is a sensitivity check. A rigorous bound with inexact quadrature would also require a bound on its integration error.
\newpage

\section{Penalty lengths and linear solvers}\label{s2}
For Table 4(a) the alternative length on an interior face is \(\ell_F=\max(H_+,H_-)\), where \(H_\pm\) are the neighboring square widths. On exterior faces \(\ell_F=h_F\). All integrals use the physical subface. At a coarse--fine interface \(\ell_F=2h_F\). On this family \(h_F\le\ell_F\le2h_F\), and consequently
\[
 R_\ell(v;f)\le R_h(v;f)\le 2^{3/2}R_\ell(v;f).
\]
This follows term by term from the powers \(3\) and \(1\) in the squared jump weights. If \(u_h^\ell\) minimizes \(R_\ell\), the density bound is \(2^{3/2}C_S\inf_{v_h}R_h(v_h;f)\). The cellwise source term is identical for the two choices.

Let \(Q\) be the weighted rectangular residual matrix, \(d\) the data vector, \(A=Q^\top Q\), \(g=Q^\top d\), and \(S_{ii}=A_{ii}^{-1/2}\). The direct solve factors \(SAS\); two correction steps use \(Q^\top(d-Qc)\). For Table 4(b), conjugate gradients starts from zero on \(SASy=Sg\), with \(c=Sy\). The relative stopping tolerance is \(10^{-10}\) with zero absolute tolerance. The true algebraic residual is recomputed after termination. If \(M\) is the density mass matrix, \(C_h^2=\lambda_{\max}(M,A)\). The condition number is \(\kappa_2(SAS)\) in the specified monomial basis.
\begin{center}\small
\begin{tabular}{@{}rrrrrr@{}}\toprule
\(N\)& DOF & \(C_h\) & \(\kappa_2(SAS)\)& Iterations & Direct CPU (s)\\\midrule
4&172&0.087962&\(2.2731\,10^2\)&63&0.001170\\
8&820&0.087369&\(2.9371\,10^3\)&157&0.004706\\
16&3,556&0.086863&\(4.3334\,10^4\)&466&0.034881\\
32&14,788&0.086788&\(6.7485\,10^5\)&1,617&0.256101\\\bottomrule
\end{tabular}
\end{center}
Times are single-thread medians on an AMD EPYC 9V74 over five runs after one warm-up. Timing starts with the assembled rectangular system and includes formation and factorization of the scaled normal matrix, the triangular solves and both corrections.

\section{Nonconvex cells and precision checks}\label{s3}
For Table 5 each parent square of side \(1/N\) contributes its upper-right quarter as one square and the other three quarters as one L-shaped hexagon. There is one polynomial on the whole hexagon. Internal subdivision lines used for integration carry no jump penalties. The free dimension is \(2N^2m_k-6N(k+1)+5\) for \(N\ge2\). The upper-right parent has two cells that each meet two exterior supporting lines. The other three corners contribute one such cell each.

One assembly restricts the fine-square residual to a common polynomial on each hexagon. A second uses polygon vertex lists, physical subfaces and Legendre moments. The mixed-precision check uses Gauss nodes refined in extended precision (64 significand bits). On all seven quadratic grids the rectangular residuals, loads, defects and updates use that precision. A binary64 sparse LU factorization (53 significand bits) supplies the initial solve and five corrections. Eight points per coordinate are used in the final integration. For Table 3 the same precision distinction applies to the cubic check through \(N=64\).
\begin{center}\small
\begin{tabular}{@{}rrrr@{}}\toprule
\(N\)&Quadratic DOF& Hexagon--square \(E_0\)& Last update in \(L^2\)\\\midrule
128&194,309&\(3.995555792618520\,10^{-5}\)&\(2.83044\,10^{-21}\)\\
256&781,829&\(1.839287052780751\,10^{-5}\)&\(3.81570\,10^{-21}\)\\\bottomrule
\end{tabular}
\end{center}
The last quadratic density rate is \(1.119250\). The cubic sequence ends at \(N=128\). The near-\(k-1\) density rates on this family are observations. The sharp lower bound in the article concerns the residual.
\newpage

\section{Equal dimensions and the upwind comparison}\label{s4}
Table 6(a) uses the smooth Poisson data \(D=2I,\ \mu=0,\ u=256[x(1-x)y(1-y)]^2\) and \(f=-2\Delta u\) on the unit square. Cell least squares (LS) and symmetric interior penalty Galerkin (SIPG) use the same grid, the same total-degree space, and the same orthonormal null-space basis for exterior trace constraints. For an \(n_x\)-by-\(n_y\) grid each system has \(n_xn_y m_k-2(k+1)(n_x+n_y)+4\) free coefficients. The least-squares weak Galerkin (LS-WG) mesh is chosen separately at each algebraic budget.
\begin{center}\small
\begin{tabular}{@{}rrrr@{}}\toprule
Degree & Dimension & Cell LS and SIPG & LS-WG\\\midrule
2&1,618&\(16\times19\)&\(8\times10\)\\
2&16,798&\(51\times57\)&\(27\times31\)\\
3&3,674&\(19\times21\)&\(11\times11\)\\
3&23,512&\(45\times54\)&\(26\times30\)\\\bottomrule
\end{tabular}
\end{center}
LS-WG uses the weak-Hessian test degree \(k-1\) in equation (3.2) of Wang and Zhang, \href{https://arxiv.org/abs/2607.12803v1}{arXiv:2607.12803v1}. The cell value, a shared face value and both shared Cartesian gradient traces enter its uncondensed count. Exterior values vanish, while exterior gradient traces remain free. The stabilization length for LS-WG is the cell diameter. Cell LS uses the face length. Removing a component of \(f\) orthogonal to the range of the weak operator changes the least-squares objective by a constant and gives the same normal equations.

Let \(h_n\) be the smaller of the adjacent normal cell widths. SIPG uses the two symmetric consistency terms and the penalty \(4(k+1)^2(n^\top Dn)/h_n\), evaluated per physical face. Scaled condition numbers use the Jacobi-scaled stiffness or normal matrix for the respective method. Six Gauss points integrate the polynomial data; eight-point calculations provide a second comparison. Table 6(b) uses the variable diffusion and nonzero drift of S1, again with identical cell LS and SIPG trial spaces for each \(k,N\). Diffusion uses the symmetric penalty terms. Transport uses \(-\int_T bu_h\cdot\nabla v\) and an upwind numerical flux, where \(b=\mu-\operatorname{Div}D\).

For the four Poisson budgets, the ratios of the cell LS density error to the SIPG density error range from about \(2.6\) to \(150\). At \(N=32\) in the variable-coefficient problem, the ratios are about \(54\) for quadratics and \(8.6\) for cubics. These are ratios of measured \(L^2\) errors. The following section evaluates the cell residual on the four computed SIPG fields.
The six-point upwind/SIPG errors for Table 6(b) are shown below. Reassembling with eight points per coordinate changes each error by less than \(10^{-8}\) in relative terms.
\begin{center}\small
\begin{tabular}{@{}rrr@{}}\toprule
Grid parameter \(N\) & Quadratic \(E_0\) & Cubic \(E_0\)\\\midrule
8 & \(2.260072065\times10^{-4}\) & \(5.821122395\times10^{-6}\)\\
16 & \(1.700582161\times10^{-5}\) & \(2.754009769\times10^{-7}\)\\
32 & \(1.452262432\times10^{-6}\) & \(1.412123568\times10^{-8}\)\\\bottomrule
\end{tabular}
\end{center}
\newpage

\section{A rational certificate for each SIPG polynomial field}\label{s5}
Number the cells of an \(n_x\)-by-\(n_y\) rectangle grid from its lower left, using zero-based indices \((i_x,i_y)\). On that cell \(s=n_xx-i_x,\ t=n_yy-i_y\), and
\[
 v(x,y)=\sum_{i+j\le k}c_{ij}P_i(2s-1)P_j(2t-1).
\]
Here \(P_i(1)=1\). The coefficient \(c_{ij}\) is the binary64 coefficient actually returned for that mode, interpreted as an exact dyadic rational. The certificate includes the exterior trace of this polynomial, including any finite-precision boundary defect.

With \(D=2I\), integrate the four squared components
\[
 V=\sum_T\norm{f+2\Delta v}^2_T,\quad
 J_0=\sum_{F\ {\rm int}}h_F^{-3}\norm{[v]}_F^2,\quad
 J_1=\sum_{F\ {\rm int}}h_F^{-1}\norm{[\nabla v]}_F^2,\quad
 B_0=\sum_{F\ {\rm ext}}h_F^{-3}\norm{v}_F^2 .
\]
The squared residual is \(V+J_0+J_1+B_0\). Interior faces are counted once. On each rational rectangle all coefficients of these integrands, including those of the prescribed source in S4, are rational. The volume rule uses nodes \(j/8,\ j=0,\ldots,8\), on each axis. Its weights are
\[
 \frac{1}{28350}(989,5888,-928,10496,-4540,10496,-928,5888,989).
\]
The \(m\)th moment is \(1/(m+1)\) for \(0\le m\le9\). Tensor products integrate the volume residual and density error since both squared integrands have coordinate degree at most eight. The same one-dimensional rule integrates the traces with the physical edge measure. Integer accumulation gives each component as a rational number.

An independent integral uses the coefficients of the shifted Legendre polynomials in powers of \(s,t\). The exact one-dimensional mass entries are \(G_{ij}=1/(i+j+1)\); the cell mass entries are the products of two such entries scaled by the cell area. Side restrictions use the same one-dimensional entries and physical lengths. On the four computed fields this second calculation reproduced the integrated components, the squared density errors and the outward-rounded bounds. The enclosures below retain enough precision to check the arithmetic of the reported bounds. Repeating the integration for exactly the same four fields requires their full coefficient vectors, which are not distributed with this preprint.

Write \(H=1/\min(n_x,n_y)\), \(\chi=\max(n_x,n_y)/\min(n_x,n_y)\), \(A_\chi=4(1+\chi)\), and \(\lambda_-=2(3.14159265)^2<2\pi^2\). Corollary 4.2 gives
\[
 S=\left[\frac{1/4+A_\chi}{\lambda_-^2}
          +\frac{(4+A_\chi)H^2}{\lambda_-}+4H^4\right](V+J_0+J_1+B_0).
\]
Replacing the true eigenvalue by \(\lambda_-\) increases the bracket. Let \(j\) be the smallest integer with \(j^2\ge10^{2d}S\). Then \(j/10^d\) rounds \(\sqrt S\) upwards. The density error bound uses only the field, source and mesh. The known density is used separately to evaluate \(E_0\) and effectivity.
\begin{center}\small
\begin{tabular}{@{}crrrr@{}}\toprule
Degree & Grid & \(R_h\)& Upper bound (\(d=6\)) & \(\sqrt S/E_0\)\\\midrule
2&\(16\times19\)&4.48245&0.718350&\(3.026\,10^3\)\\
2&\(51\times57\)&1.40745&0.211703&\(4.060\,10^4\)\\
3&\(19\times21\)&0.244011&0.037825&\(7.738\,10^3\)\\
3&\(45\times54\)&0.0372366&0.005715&\(5.314\,10^4\)\\\bottomrule
\end{tabular}
\end{center}
For a check using only the numbers below, let \(a=\lfloor 10^{12}R_h^2\rfloor\). Then
\(a/10^{12}\le R_h^2<(a+1)/10^{12}\).
At both endpoints, multiplying by the bracket in \(S\) and rounding the square root upward to six decimals gives the same result.
\begin{center}\small
\begin{tabular}{@{}crrr@{}}\toprule
Degree & Grid & \(a\) & Upper bound\\\midrule
2 & \(16\times19\) & \(20092391394703\) & \(0.718350\)\\
2 & \(51\times57\) & \(1980917657928\) & \(0.211703\)\\
3 & \(19\times21\) & \(59541495111\) & \(0.037825\)\\
3 & \(45\times54\) & \(1386563465\) & \(0.005715\)\\\bottomrule
\end{tabular}
\end{center}
\newpage

\section{Three-dimensional diffusion}\label{s6}
All three cube tests use \(u=64\prod_{i=1}^3x_i(1-x_i)\), strongly constrained total-degree quadratics, and square faces of diameter \(\sqrt{2}/N\). For \(D=\operatorname{diag}(1,2,3)\) and \(\operatorname{diag}(1,1,5)\) set \(\mu=(1,-1,1)^\top/4\) and \(f=-D:\nabla^2u+\mu\cdot\nabla u\). The minima of \(\lvert I-\gamma D\rvert_F^2\) are \(3/7\) and \(32/27\), respectively. For the variable-coefficient case let \(D_{ii}=i+x_i^2/8\) and \(\mu=(1+x_1,-1+2x_2,1-x_3)^\top/4\); all off-diagonal entries vanish. Differentiating the forward coefficient products gives \(\operatorname{Div}D=x/4\), \(\operatorname{div}(\mu-\operatorname{Div}D)=-1/4\) and
\[
 \mathcal Lw=-\sum_{i=1}^3(i+x_i^2/8)\partial_{ii}w+
    \tfrac14(1-x_1,-1,1-3x_3)\cdot\nabla w-\tfrac14w .
\]
For the three tests the squared residual, trace and density-error integrands have coordinate degree at most four. Three Gauss points per direction suffice. Four-point reassembly gives the same displayed values. On the \(N=24\) variable grid there are \(13{,}824\) cells and \(118{,}360\) free coefficients. From \(N=20\) to \(24\), the rate denominator is \(\log(24/20)\). The residual and \(L^2\) orders are \(1.107975\) and \(2.276780\). A separate check assembles the normal matrix from four-point cell and face integration blocks, factors the scaled matrix by sparse Cholesky, and evaluates the residual and density error on the reconstructed field. It reproduces the displayed values on all thirteen grids. These finite-grid measurements do not establish a limiting three-dimensional rate.

\section{Residual-driven refinement and data oscillation}\label{s7}
The marked and control sequences start with sixteen squares and \(k=3\). Each interior face contributes half its squared indicator to each owner. Mark enough cells in decreasing indicator order to cover half the total \(R_h^2\), including ties within \(10^{-11}\) times the largest squared indicator. Split selected squares into four and recursively refine as needed to maintain two-to-one face balance. The uniform sequence refines every cell. Each level is solved anew. In both sequences the interface \(x=1/3\) only splits volume quadrature.

For a cut cell let \(\Pi_T\) be the \(L^2(T)\) projection onto \(\PP_1(T)\). Since \(-\Delta v_h|_T\in\PP_1(T)\), the component \(\norm{f-\Pi_Tf}_T^2\) of the squared volume residual depends only on the data. Three-point tensor integration on each part of the cut suffices for the affine projection and its squared error. On the two marked meshes first reaching \(0.020\) and \(0.015\), these contributions account for \(94.75\%\) and \(90.89\%\) of \(R_h^2\), and for \(99.01\%\) of its decrease between these meshes. The corresponding \(E_0\) falls by \(2.72\%\). On the uniform \(N=64\) grid, the cut contribution is \(99.98\%\) of \(R_h^2\). The explicit factor \(3/(2\pi^2)+2/64^2\) yields an upper bound about \(2.15\,10^4 E_0\).

Figure 2 shows the actual meshes at the first \(0.030\) and \(0.015\) crossings (100 and 262 cells). As a fitted control, \(N=6,12,24,48\) places \(x=1/3\) on a grid line. On a right-hand square of width \(H=1/N\), the squared affine projection distance is \(2H^6/45\). Summing over the \(2N^2/3\) such cells gives the cubic residual lower bound \(2H^2/\sqrt{135}\).
\newpage

\section{Critical drift and short interior subfaces}\label{s8}
\textbf{Two triangles (Table 9).} Split the unit square on \(y=x\), take \(D=I,\ \mu=-\beta(x,y)^\top\), and prescribe \(u=30x(1-x)y(1-y)\), of unit \(L^2\) norm. Let \(\phi\) be the conforming quadratic diagonal-midpoint basis function. Its two triangle restrictions, extended by zero, span the broken space. In this normalization
\[
 \int_\Omega\phi=1/3,\qquad \norm{\nabla\phi}^2=16/3,\qquad
 \norm{\phi}^2=8/45,\qquad a_\beta=8(30-\beta)/45.
\]
The manufactured load pairs to \(8-3\beta/7\) with \(\phi\). Thus the value at \(\beta=30\) is \(-34/7\). Both Galerkin systems are singular with incompatible right-hand sides. For cell LS the eigenvalues there are \(8488/15\) and \(576\), and \(E_0=0.2818\). At \(\beta=0\) both triangle bases are harmonic on their own cells, so the LS right-hand side vanishes and \(E_0=1\). Eight-point integration following a triangle-to-square mapping was checked against exact monomial moments.

\textbf{Refining family (Table 10).} Divide the square into \(N^2\) squares and bisect each on its southwest-to-northeast diagonal. After boundary elimination there are \((2N-1)^2\) free conforming quadratic nodes. Physical integrals of the polynomial bases form the stiffness, drift and mass matrices \(K,G,M\). They obey \(G+G^\top=-2M\). For \(N=1\) the root is exactly \(30\). For \(N=2,3,4,6,8\) candidate intervals from generalized eigenvalues were tested by clearing denominators and evaluating both determinants with integer arithmetic. The determinants have opposite signs at the recorded endpoints. These certificates establish existence of a root in each interval without assigning a branch to it.

\textbf{Short subfaces (Table 11).} In a fixed \(4\times4\) mesh subdivide the square \([1/2,3/4]^2\) into \(m^2\) equal cells. The remaining 15 cells are unaltered. The minimum ratio of the subface length to the larger adjacent square width is \(1/m\). The weights always use the actual common subface. The coefficient field and smooth density are those of S1. Compute \(C_h\) from the generalized mass-to-normal spectrum, and \(\kappa_2(SAS)\) from the extremal eigenvalues of the scaled normal matrix. The associated Rayleigh quotients are checked in the rectangular factors. For the first three grids a dense eigensolve also gives both quantities. An independent Legendre-moment assembly checks residuals and density errors on all six grids. The six- and eight-point quadrature results and the independent moment calculation agree on both \(R_h\) and \(E_0\) to within \(10^{-12}\) in relative terms over the six grids. Dense spectral comparisons were made for \(m=1,2,4\).
\begin{center}\small
\begin{tabular}{@{}rrrr@{}}\toprule
\(m\)& Free coefficients & \(C_h\)& \(\kappa_2(SAS)\)\\\midrule
1 & 52 & 0.09265 & \(3.890\,10^1\)\\
8 & 430 & 0.08341 & \(1.986\,10^4\)\\
32&6,190&0.08114 & \(4.782\,10^6\)\\\bottomrule
\end{tabular}
\end{center}
These data separate \(L^2\) stability from the conditioning of the chosen basis. The convergence theorem in the article requires the additional face-size and boundary-approximation assumptions.
\newpage

\section{Absorbing diffusions and independent exit references}\label{s9}
The initial law is uniform with total mass one on \(\Omega=(0,1)^2\), the source is \(f=1\), and the density vanishes on all four sides. The integral of the forward occupation density is the mean time to exit. The side flux is the integral of \(J(u)\cdot n\) using the outward normal. Compute each side separately and sum the unnormalized fluxes. Six-point forward assemblies were repeated with eight points. Occupation and flux integrals use two additional points per direction.

\textbf{Ornstein--Uhlenbeck drift (Table 12(a)).} For \(D=I\), \(\mu=-4(x-(1/2,1/2)^\top)\), and side \(H=1/N\), put \(U=2\sqrt2,\ \lambda_1=2\pi^2\). The bound reported in the article is
\[
 C_\mu(H)R_h=
 \left(3/\lambda_1+2H^2\right)
 \frac{1+UH}{1-U/\sqrt{\lambda_1}}\,R_h .
\]
For a closed cell \(T\), the minimum of its binary64 quadratic is obtained in exact rational arithmetic from its four corners, stationary points on the four edges and any interior minimum. A flat minimum also meets an edge. All four grids give a zero global minimum and a zero negative-part norm. This is a property of those specific fields. For
\(d_T=\int_{\partial T}J(v)|_T\cdot n_T-\int_T f\), the recorded imbalance is \(I_h=(\sum_T d_T^2/|T|)^{1/2}\). Interior flux uses both outward traces. Each cell contributes four signed side integrals. Adding the two traces from adjacent cells gives the integrated interior jump. The sum of these defects equals exterior flux plus summed interior jumps minus one. At \(N=32\) the exterior flux is \(0.998259\) and the occupation mass is \(0.0428974\).

The table gives the signed sum of the two outward traces on interior faces alongside the exterior flux and the norm of the cell balance defects. The minimum over all closed cells was zero on every grid.
\begin{center}\small
\begin{tabular}{@{}rrrrr@{}}\toprule
\(N\)&Cells& Exterior flux & Interior sum & \(I_h\)\\\midrule
4 & 16 & 0.748452 & -0.079875 & 0.440230\\
8 & 64 & 0.957202 & -0.041971 & 0.201103\\
16 & 256 & 0.991818 & -0.014754 & 0.106524\\
32 & 1,024 & 0.998259 & -0.004602 & 0.056791\\\bottomrule
\end{tabular}
\end{center}

\textbf{Anisotropic drift-diffusion (Table 12(b)).} Here \(D=\operatorname{diag}(1,4)\), \(\mu=(4,0)^\top\), and the negative backward generator is
\(\mathcal B=-\partial_{xx}-4\partial_{yy}-4\partial_x\).
The mean exit time \(z\) solves \(\mathcal Bz=1\) with zero boundary data. The probability \(q_s\) of exit through side \(s=L,R\) solves \(\mathcal Bq_s=0\), with value one on that open side and zero on the other open sides. The corner values have no effect. For zero forward trace the Green identity gives
\[
 \int_\Omega[(\mathcal Lu)v-u\mathcal Bv]\dd x
     =\int_{\partial\Omega} vJ(u)\cdot n\dd s .
\]
Taking \(v=z\) identifies \(\int_\Omega u=\int_\Omega fz\). Approximating the side indicator by smooth boundary data gives \(\int_sJ(u)\cdot n=\int_\Omega fq_s\).

For positive odd \(n\) set \(k_n=n\pi\), \(\gamma_n=(4+4k_n^2)^{1/2}\). The two homogeneous profiles for separation in \(\sin(k_n y)\) solve \(-H''-4H'+4k_n^2H=0\) and equal one at their indicated endpoint:
\[
 H_{L,n}=e^{-2x}\frac{\sinh(\gamma_n(1-x))}{\sinh\gamma_n},
 \qquad H_{R,n}=e^{2(1-x)}\frac{\sinh(\gamma_n x)}{\sinh\gamma_n}.
\]
Write \(A_{s,n}=\int_0^1H_{s,n}(x)\dd x\). The sine coefficients of the unit source in \(y\) are \(4/k_n\). Those of \(q_s\) are \(4H_{s,n}/k_n\) and those of \(z\) are \((1-H_{L,n}-H_{R,n})/k_n^3\). Integration in \(y\) contributes \(2/k_n\), so
\[
 P_s=\sum_{n\ {\rm odd}}\frac{8A_{s,n}}{k_n^2},\qquad
 \bar\tau=\sum_{n\ {\rm odd}}\frac{2(1-A_{L,n}-A_{R,n})}{k_n^4}.
\]

\clearpage
\subsection*{Truncation and independent reference checks}
The mode maximum principle gives \(0\le H_{L,n}+H_{R,n}\le1\). At distance \(r\) from the respective side each profile is bounded above by \(e^{-(\gamma_n-2)r}/(1-e^{-2\gamma_n})\). Since \(\gamma_n-2\ge(2\pi-2)n\), both integrals satisfy \(A_{s,n}\le(c_0n)^{-1}\) with \(c_0=(1-e^{-2\gamma_1})(2\pi-2)\). Bound the discarded odd modes by the sum over all integers above \(M\), and use the integral test. The omitted parts satisfy
\[
 0\le\bar\tau-\bar\tau_M\le \frac{2}{3\pi^4 M^3},\qquad
 0\le P_s-P_{s,M}\le\frac{4}{\pi^2c_0 M^2}.
\]
At \(M=65{,}535\) the upper bounds on the tails are \(2.44\,10^{-17}\) for time and \(2.21\,10^{-11}\) for each side probability, rounded up. Evaluation uses decaying exponentials. Independent boundary-value collocation checks modes \(1,3,9\); doubling the cutoff checks the tail estimates. Reflecting the horizontal drift interchanges the two vertical-side observables.
\begin{center}\small
\begin{tabular}{@{}lrr@{}}\toprule
Observable & Backward partial sum & Forward field, \(N=64\)\\\midrule
Mean time & 0.0140155929 & 0.0139934\\
Left exit & 0.1003796686 & 0.10068\\
Right exit& 0.1810245585 & 0.18028\\\bottomrule
\end{tabular}
\end{center}
The coarsest forward grid reverses the two side probabilities. The next four grids recover their ordering. The finest forward mean time differs from the backward reference by \(0.1582\%\).

An independent check uses the forward equation. Set \(u=e^{2x}v\). Then
\(-v_{xx}-4v_{yy}+4v=e^{-2x}\) with zero trace. For \(k=n\pi\) and \(a=\sqrt{k^2+4}/2\), integrating the \(n\)th \(x\)-sine coefficient of \(v\) over \(y\) gives
\[
 Y_n=\frac{2k(1-(-1)^ne^{-2})}{(k^2+4)^2}
      \left(1-\frac{2}{a}\tanh(a/2)\right).
\]
The mean time, left exit and right exit are the sums of
\(Y_n k(1-(-1)^ne^2)/(k^2+4)\), \(kY_n\) and \(-e^2(-1)^nkY_n\), respectively, over all \(n\ge1\). At the two sides the forward density vanishes, so only the outward diffusion flux contributes. Summing the leading \(k^{-2}\) and \(k^{-3}\) terms analytically accelerates the flux series. At \(262{,}144\) modes the three values are \(0.0140155929063\), \(0.100379668613\) and \(0.181024558476\). They agree with the backward references within the stated tail bounds and floating-point precision.

\section{Interpreting the exit and refinement diagnostics}\label{s10}
Figure~3 of the article uses the computed outward flux through each side directly. In panel (a) the horizontal lines give the independent backward probabilities in S9. In panel (b) the mass deficit is \(100(1-Q_{\partial,h})\), where \(Q_{\partial,h}\) is the sum of all four outward fluxes for unit source. The reported side fluxes have not been rescaled to sum to one.

For the anisotropic problem the following summaries use the signed order margin \(Q_{R,h}-Q_{L,h}\) and the relative mean-time error \(100|\bar\tau_h-\bar\tau|/\bar\tau\), with the backward partial sum from S9.
\begin{center}\small
\begin{tabular}{@{}rrrr@{}}\toprule
\(N\)&\(Q_{R,h}-Q_{L,h}\)& Mean-time error (\%) & Mass deficit (\%)\\\midrule
4 & -0.059956 & 44.0918 & 46.2854\\
8 & 0.027265 & 12.3946 & 13.9987\\
16 & 0.064454 & 2.8846 & 3.5495\\
32 & 0.076358 & 0.6716 & 0.8447\\
64 & 0.079594 & 0.1582 & 0.1915\\\bottomrule
\end{tabular}
\end{center}

The margin changes sign between the first and second meshes. The flux deficit measures global balance and the side margin measures exit ordering. A bound on the density in \(L^2\) alone does not furnish an error bound on each boundary flux. On the other benchmarks a first mesh has no two-level rate, and at the critical drift the blank Galerkin error represents a singular system with an incompatible load.

\end{document}